\documentclass[11pt]{amsart}
\usepackage[T1]{fontenc}
\usepackage[utf8]{inputenc}
\usepackage{amsmath,amssymb,amsthm,mathtools}
\usepackage[margin=1.15in]{geometry}
\usepackage{tikz}
\usetikzlibrary{decorations.pathreplacing}
\usepackage[colorlinks,linkcolor=blue,citecolor=blue,urlcolor=blue]{hyperref}

\newtheorem{theorem}{Theorem}[section]
\newtheorem{proposition}[theorem]{Proposition}
\newtheorem{lemma}[theorem]{Lemma}

\theoremstyle{definition}

\theoremstyle{remark}
\newtheorem{remark}[theorem]{Remark}

\newcommand{\N}{\mathbb{N}}
\newcommand{\Z}{\mathbb{Z}}
\renewcommand{\P}{\mathbb{P}}
\newcommand{\E}{\mathbb{E}}
\newcommand{\cG}{\mathcal{G}}
\newcommand{\cF}{\mathcal{F}}
\newcommand{\cT}{\mathcal{T}}
\newcommand{\cJ}{\mathcal{J}}
\newcommand{\cK}{\mathcal{K}}
\newcommand{\cH}{\mathcal{H}}
\newcommand{\cD}{\mathcal{D}}
\newcommand{\fh}{\mathfrak{h}}
\newcommand{\Fl}{\cF^{\leftarrow}}
\newcommand{\Fr}{\cF^{\rightarrow}}
\newcommand{\Gl}{\Gamma^{\leftarrow}}
\newcommand{\Gr}{\Gamma^{\rightarrow}}
\newcommand{\one}{\mathbf{1}}
\newcommand{\Dg}[3]{#1^{(#2)}_{#3}}
\newcommand{\cA}{\mathcal{A}}
\newcommand{\wn}{w^{(n)}}

\title[Gilbreath's conjecture for a sieved random set]{Gilbreath's conjecture for a sieved random set:\\ Granville's model}
\author{Miguel Esteban Perez Ibarra}
\author{Jaziel Flores Rodriguez}
\date{December 10, 2026}

\begin{document}

\begin{abstract}
Chase, Hunter and Tao proved that the analogue of Gilbreath's conjecture holds almost surely when the
normalized prime gaps are replaced by independent geometric random variables (Cram\'er's model), and left
aside Granville's refinement of that model, in which integers with a small prime factor are discarded
before the random selection. In Granville's model the gaps are neither independent nor free of local
obstructions. We prove that the analogue of Gilbreath's conjecture holds almost surely for the gap
sequence of a single random set of Granville type, in the dyadic specification of Banks, started at the
first block on which the model sieves by~$2$. The proof uses the tower machinery of Chase--Hunter--Tao
with three new ingredients: a weighted form of their tower lemma that needs conditional escape from
$2$-separated sets only on a positive proportion of indices; an explicit formula for the law of a gap
given all later elements of the set; and an elementary second-moment count showing that a positive
proportion of sieve survivors have a pair of survivors at distance $2$ nearby on both sides. No
lower-bound sieve is used. We also describe the argument geometrically: adjoining an element at either
end of a sequence folds a half-line along a diagonal of the array, as in Muney's work on extensions of
Gilbreath sequences, and the proof shows that for a positive proportion of the gaps the folded point has
two adjacent positions, each with conditional probability at least a constant multiple of the
selection probability. In these terms we prove a stronger
statement: almost surely, from some point on, the values of the next gap that keep the new diagonal
entry in $\{0,1\}$ form a full interval $[0,\sigma_n+1]$, where $\sigma_n$, the sum of the last
antidiagonal of the array, is at least $cn/\log n$ after $n$ gaps.
\end{abstract}

\maketitle

\section{Introduction}

\subsection{Gilbreath arrays}
For a sequence $a=(a_0,a_1,\dots)$ of non-negative integers define
\[
 \Dg{a}{0}{j}=a_j,\qquad \Dg{a}{r+1}{j}=\bigl|\Dg{a}{r}{j+1}-\Dg{a}{r}{j}\bigr| \qquad (r,j\ge 0).
\]
The entry $\Dg{a}{r}{j}$ depends only on $a_j,\dots,a_{j+r}$. We draw the array as a triangle, with
$\Dg{a}{r+1}{j}$ below and between $\Dg{a}{r}{j}$ and $\Dg{a}{r}{j+1}$ (Figure~\ref{fig:fold}). The
\emph{left diagonal} is $(\Dg{a}{r}{0})_{r\ge0}$. Gilbreath's conjecture is equivalent to the statement that for the normalized
prime gaps $a_j=(p_{j+3}-p_{j+2})/2-1$ the left diagonal takes values in $\{0,1\}$ only
\cite[\S1.1]{CHT}. Chase, Hunter and Tao \cite[Theorem~1.2]{CHT} proved that if the $a_j$ are independent
geometric variables with parameters $2/(2+\log(j+1))$, then almost surely $\Dg{a}{r}{0}\le 1$ for all
large~$r$.
Their footnote~2 notes that the refined Cram\'er--Granville model \cite{Gr} predicts local correlations
between gaps and is not studied there. Arzeno \cite{Ar} formalized \cite[\S\S3--4]{CHT} in Lean~4 and
proved the corresponding statement for processes that walk on a wheel of residues with geometric jumps,
including a growing wheel whose residue is resampled at epoch boundaries; these processes are not the
gap sequence of one random set.

\subsection{Random sets with a sieve}
Let $S=\{s_1<s_2<\cdots\}$ be an infinite set of odd positive integers (the \emph{survivors}) and let
$q_j\in(0,\tfrac12]$ with $\sum_j q_j=\infty$. Let $(\xi_j)_{j\ge1}$ be independent with
$\P(\xi_j=1)=q_j=1-\P(\xi_j=0)$, and put
\[
 \cG=\{s_j:\xi_j=1\}=\{g_0<g_1<g_2<\cdots\},\qquad X_i=\frac{g_{i+1}-g_i}{2}-1\in\N .
\]
Almost surely $\cG$ is infinite. Write $\tau_i$ for the index of $g_i$, so $g_i=s_{\tau_i}$, and
\[
 N_j=\sum_{l<j}\xi_l,\qquad \mu_j=\E N_j=\sum_{l<j}q_l ,
\]
so that $\{\tau_i=j\}=\{\xi_j=1,\ N_j=i\}$.

An index $a$ is a \emph{twin start} if $s_{a+1}=s_a+2$. For $W\ge1$ an index $j$ is \emph{forward
$W$-good} if there is a twin start $a$ with $j<a$ and $a+1\le j+W$; it is \emph{backward $W$-good} if there
is a twin start $b$ with $j-W\le b$ and $b+1<j$; it is \emph{$W$-good} if both hold. These properties are
monotone in $W$.

For $n\ge2$ let
\[
 J_n=\{j:\tfrac n4\le\mu_j\le 2n\},\quad q_*(n)=\min_{j\in J_n}q_j,\quad q^*(n)=\max_{j\in J_n}q_j,
\]
\[
 j_1(n)=\min\{j:\mu_j\ge\tfrac{5n}{8}\},\qquad j_2(n)=\min\{j:\mu_j\ge\tfrac{7n}{8}\}.
\]

\begin{theorem}\label{thm:abstract}
Assume that there are constants $\Lambda\ge1$ and $\kappa\in(0,1]$ and integers $D_n\ge1$ such that, for
all sufficiently large $n$,
\begin{enumerate}
\item[(H1)] $q^*(n)\le\Lambda\,q_*(n)$;
\item[(H2)] $n\,q_*(n)/\log n\to\infty$;
\item[(H3)] at least $\kappa\,(j_2(n)-j_1(n))$ of the indices $j\in[j_1(n),j_2(n))$ are $W_n$-good, where
 $W_n=\bigl\lceil \log(32\Lambda/\kappa)/q_*(n)\bigr\rceil$;
\item[(H4)] $D_n\log n=o(n\,q_*(n))$, and almost surely $\max_{t<n}X_t\le D_n$ for all large $n$.
\end{enumerate}
Then almost surely $\Dg{X}{n-1}{0}\le1$ for all sufficiently large $n$.
\end{theorem}

\subsection{Granville's model}
Following Banks \cite[\S2]{Ba}, let $A(u)=\log u\cdot e^{-\sqrt{\log\log u}}$ and, for $k\ge 2$,
\[
 A_k=A(2^k),\qquad Q_k=\prod_{p\le A_k}p ,\qquad \mathfrak{B}_k=(2^k,2^{k+1}].
\]
On the block $\mathfrak B_k$ the integers $m$ with $\gcd(m,Q_k)>1$ are discarded and each remaining $m$ is
kept independently with probability $Q_k/(\varphi(Q_k)\log m)$. One has $A_k<2$ exactly for $k\le12$, so
below $2^{13}=8192$ nothing is discarded, even numbers occur and gaps may be odd.

\begin{theorem}\label{thm:granville}
Let $k_0\ge13$ and
\[
 S=\bigcup_{k\ge k_0}\{m\in\mathfrak B_k:\gcd(m,Q_k)=1\},\qquad
 q(m)=\frac{Q_k}{\varphi(Q_k)\log m}\quad(m\in S\cap\mathfrak B_k).
\]
Then the hypotheses of Theorem~\ref{thm:abstract} hold with $\Lambda=4$, $D_n=\lceil\sqrt n\,\rceil$ and an
absolute constant $\kappa>0$. Consequently, for the random set $\cG$ of Granville's model restricted to
$(2^{k_0},\infty)$, almost surely $\Dg{X}{r}{0}\le1$ for all sufficiently large $r$.
\end{theorem}

\begin{remark}[Scope]\label{rem:scope}
(a) Theorem~\ref{thm:granville} concerns the tail set $\cG\cap(2^{k_0},\infty)$. Removing an initial
segment of a sequence changes its left diagonal, so the statement for Banks's set from $n\ge3$ does not
follow formally; there one has to work with unnormalized gaps and treat the finitely many odd gaps below
$8192$ separately. We do not do this.

(b) In terms of $\cG$ itself: the rows $r\ge1$ of the absolute-difference array of
$(g_i)$ are $2(X_i+1)$ for $r=1$ and $2\Dg{X}{r-1}{\cdot}$ for $r\ge2$, so Theorem~\ref{thm:granville}
says that their first entries are eventually in $\{0,2\}$.

(c) Hypothesis (H3) is used with windows of about $1/q_*$ survivors, and Section~\ref{sec:twin} provides
windows of about $\log z$ survivors at sieve level $z$. The argument therefore needs $q\ll 1/\log z$; it
does not cover, for example, $q$ bounded below with $z\to\infty$. Worst-case windows (the analogue of
Jacobsthal's function for pairs $m,m+2$) are never used.
\end{remark}

\subsection{The geometric picture}\label{sec:picture}
The array has two families of characteristic lines. The entry $\Dg{a}{r}{j}$ lies on the \emph{left
diagonal} $\Dg{a}{0}{j},\Dg{a}{1}{j},\dots$ issued from $a_j$ and on the \emph{right antidiagonal}
$\Dg{a}{0}{j+r},\Dg{a}{1}{j+r-1},\dots$ issued from $a_{j+r}$. Adjoining a new term $a_n$ on the right
creates exactly one new right antidiagonal, and it is obtained from the previous one by folding: if
$w_0,w_1,\dots,w_{n-1}$ is the right antidiagonal issued from $a_{n-1}$, the new one is
\[
 x_0=a_n,\qquad x_{r+1}=|x_r-w_r|\quad(0\le r<n),
\]
and $x\mapsto|x-w|$ folds the half-line $[0,\infty)$ at the point $w$. So the previous antidiagonal is a
list of creases, the new term is a marked point, and the successive positions of the marked point are
the creases for the next term. This is the folding map of Muney \cite{Mu}; the same recursion is used
in \cite[\S5]{VG}. Adjoining a term on the left does the same with left diagonals.

Section~\ref{sec:folding} records three properties of a composition of folds. It moves adjacent integers
to adjacent integers; this is the separation lemma of \cite{CHT}, on which their proof and ours rest.
A point beyond the sum $\sigma$ of the creases is only translated, so the new entry of the left
diagonal is at least $a_n-\sigma$. And the values of $a_n$ for which this entry is $0$ or $1$ fill the
interval $[0,\sigma+1]$ exactly when the antidiagonal is \emph{complete} in the sense of Muney's
criterion.

In these terms the proof of Theorem~\ref{thm:abstract} reads as follows. If $\Dg{X}{n-1}{0}\ge2$, a tower
of \cite{CHT} forces, for \emph{every} index $m<n$, a fold of the point $X_m$, from the left or from the
right, to land in a two-point set $\{0,d\}$ with $d\ge2$; hence $X_m$ lies in a set without two
adjacent integers which is determined by the elements of $\cG$ on one side of the gap. In a sieved
random set, once the elements on one side of a gap are given, the gap takes two adjacent values, each
with conditional probability at least $c_0q_*$, as soon as the survivors on the other side contain a
nearby pair at distance $2$ (Sections~\ref{sec:laws}--\ref{sec:good}). Section~\ref{sec:twin} shows that this
happens on both sides for a positive proportion of the survivors, and the weighted tower lemma of
Section~\ref{sec:weighted} asks for nothing at the other indices.

Section~\ref{sec:window} looks at all the values that the next gap could take, rather than at the one
the model happens to choose. For $n\ge1$ let
\[
 \wn=\bigl(\Dg{X}{r}{n-1-r}\bigr)_{0\le r<n},\qquad \sigma_n=\sum_{r<n}\wn_r ,
\]
the right antidiagonal issued from $X_{n-1}$ and its sum.

\begin{theorem}\label{thm:complete}
Assume \textup{(H1)--(H4)}. There is a constant $c>0$ depending only on $\Lambda$ and $\kappa$ such that,
almost surely, for all sufficiently large $n$:
\begin{enumerate}
\item[(i)] $\wn_r\le1+\sum_{r<i<n}\wn_i$ for every $r<n$;
\item[(ii)] for every integer $v\ge0$, the sequence $e=(X_0,\dots,X_{n-1},v)$ has $\Dg{e}{n}{0}\le1$ if and
 only if $v\le\sigma_n+1$;
\item[(iii)] $\sigma_n\ge c\,n\,q_*(n)$.
\end{enumerate}
In particular this holds for the random set of Theorem~\ref{thm:granville}, where
$\sigma_n\ge c'n/\log n$ with an absolute constant $c'>0$.
\end{theorem}

For $r=n-1$, (i) is the conclusion $\Dg{X}{n-1}{0}\le1$ of Theorem~\ref{thm:abstract}; (i) for all $r$ is
Muney's criterion, and (ii) follows from it. In terms of the set: almost surely, for all large $n$, an
integer $g>g_n$ of the parity of $g_n$, adjoined to $g_0,\dots,g_n$ as the next element, makes the new
entry of the left diagonal of the array of normalized gaps $0$ or $1$ (that is, the new first entry of
the difference array of the $g_i$ equal to $0$ or $2$, as in Remark~\ref{rem:scope}(b)) if and only if
$g\le g_n+2\sigma_n+4$. In Granville's model this window
has length at least $c'n/\log n$, against gaps of size at most $\sqrt n$ and typically of size $\log n$;
computations suggest that $\sigma_n\sim n/2$ (Remark~\ref{rem:bc}).

\subsection{Outline}
Section~\ref{sec:towers} sets up the folding maps and recalls the tower decomposition of \cite{CHT}.
Section~\ref{sec:weighted} proves a weighted tower lemma. Sections~\ref{sec:laws} and~\ref{sec:pb} compute the conditional laws of a gap in a
fixed random set and bound a ratio of Poisson-binomial probabilities. Section~\ref{sec:good} shows that a
positive proportion of indices are good, and Section~\ref{sec:proof1} proves Theorem~\ref{thm:abstract}.
Sections~\ref{sec:twin} and~\ref{sec:proof2} contain the arithmetic and prove Theorem~\ref{thm:granville}.
Section~\ref{sec:window} proves Theorem~\ref{thm:complete}.

\subsection{Status}\label{sec:status}
Proposition~\ref{prop:towers} and Lemma~\ref{lem:sep} are theorems of \cite{CHT}; they are formalized in
\cite{Ar}, and we have rebuilt that formalization. Everything else in this paper is new and is \emph{not}
formalized. The argument was developed with the help of an AI assistant (see the Acknowledgements). An
earlier outline was examined by an AI-assisted checking pass, which led to the restriction in
Remark~\ref{rem:scope}(a),(c) and to several corrections; Lemmas~\ref{lem:weighted}
and~\ref{lem:backward} were in addition tested by exact enumeration on small models. A second such pass
on the present text, which re-derived the inequalities and recomputed the constants, found no error
affecting the theorems and a number of misstatements and one-line omissions, which are corrected here.
Further numerical checks are listed in Remark~\ref{rem:checks}.

Sections~\ref{sec:picture}, \ref{sec:folding} and~\ref{sec:window}, the proof given for
Lemma~\ref{lem:sep}, the geometric comments in Sections~\ref{sec:towers}, \ref{sec:weighted}
and~\ref{sec:good} and the figures were added on December~10, 2026, after those two passes, and have not been through
one. The statements and proofs of Theorems~\ref{thm:abstract} and~\ref{thm:granville} are unchanged.
Of the added material, Lemmas~\ref{lem:corner} and~\ref{lem:fold} are elementary,
Proposition~\ref{prop:complete} is due to Muney \cite{Mu}, and all three were tested by enumeration
(Remark~\ref{rem:checks}); Theorem~\ref{thm:complete}, with Lemmas~\ref{lem:odd} and~\ref{lem:deep},
is new, and its proof was examined by one further AI-assisted checking pass, which is described in
Remark~\ref{rem:checks}; Remarks~\ref{rem:growth}--\ref{rem:erosion} report computations and what is
known from \cite{Mu,No,Pl,Ro}. The paper has not been peer reviewed.

\section{Folds and towers}\label{sec:towers}

\subsection{Folding}\label{sec:folding}
For an integer $c\ge0$ let $\varphi_c(x)=|x-c|$. This map folds the half-line $[0,\infty)$ at $c$: it
turns the segment $[0,c]$ over onto itself and translates $[c,\infty)$ onto $[0,\infty)$. For a finite
sequence $w=(w_0,\dots,w_{I-1})$ of non-negative integers put
\[
 F_w=\varphi_{w_{I-1}}\circ\dots\circ\varphi_{w_1}\circ\varphi_{w_0},\qquad |w|=w_0+\dots+w_{I-1},
\]
with $F_w$ the identity when $I=0$. Intervals $[a,b]$ below are intervals of integers.

\begin{lemma}[Corner folds]\label{lem:corner}
Let $e$ be a sequence of non-negative integers and $I,j\ge0$. Then
\begin{align*}
 \Dg{e}{I}{j}&=F_w(e_{j+I}),&& w_r=\Dg{e}{r}{j+I-1-r}\quad(0\le r<I),\\
 \Dg{e}{I}{j}&=F_{w'}(e_j),&& w'_r=\Dg{e}{r}{j+1}\quad(0\le r<I).
\end{align*}
The sequence $w$ depends only on $e_j,\dots,e_{j+I-1}$, and $w'$ only on $e_{j+1},\dots,e_{j+I}$.
\end{lemma}

\begin{proof}
Put $x_r=\Dg{e}{r}{j+I-r}$ for $0\le r\le I$. Then $x_0=e_{j+I}$ and
$x_{r+1}=|\Dg{e}{r}{j+I-r}-\Dg{e}{r}{j+I-r-1}|=|x_r-w_r|$, so $\Dg{e}{I}{j}=x_I=F_w(e_{j+I})$. In the same
way $y_r=\Dg{e}{r}{j}$ satisfies $y_0=e_j$ and $y_{r+1}=|w'_r-y_r|$. The entry $w_r$ depends on
$e_{j+I-1-r},\dots,e_{j+I-1}$ and $w'_r$ on $e_{j+1},\dots,e_{j+1+r}$.
\end{proof}

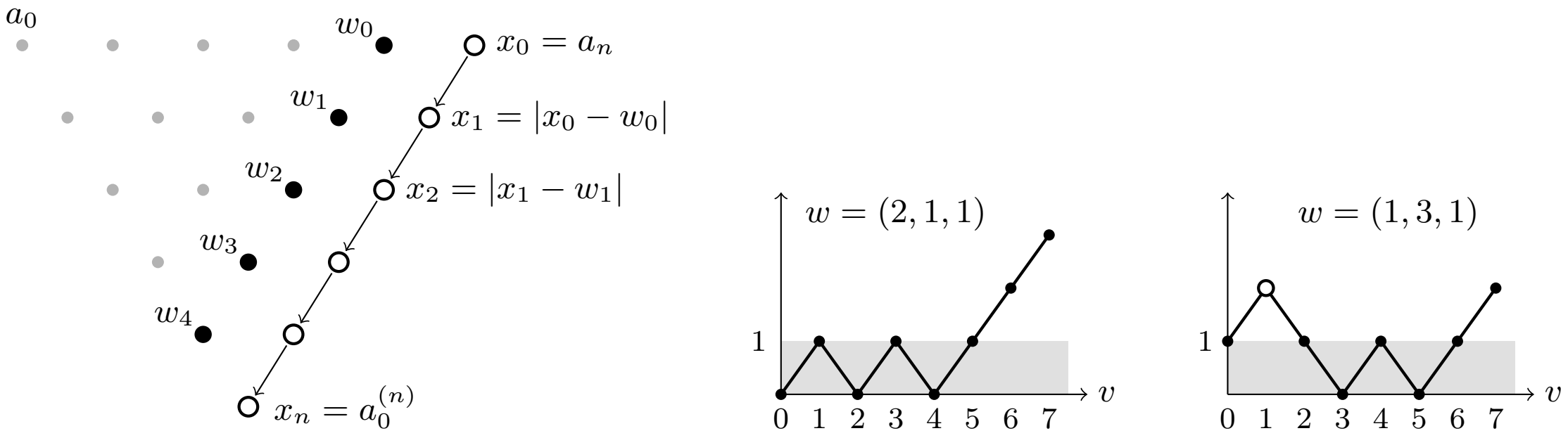
\begin{figure}[t]
\centering
\begin{tikzpicture}[x=0.85cm,y=0.68cm,font=\footnotesize,baseline=(current bounding box.south)]
 \foreach \r in {0,...,4}{
   \pgfmathtruncatemacro{\m}{4-\r}
   \foreach \j in {0,...,\m}{\fill[black!30] (\j+0.5*\r,-\r) circle (1.6pt);}
 }
 \foreach \r in {0,...,4}{
   \fill (4-0.5*\r,-\r) circle (2.3pt);
   \node[above left=-1.5pt] at (4-0.5*\r,-\r) {$w_{\r}$};
 }
 \foreach \r in {0,...,5}{\draw[thick] (5-0.5*\r,-\r) circle (2.5pt);}
 \foreach \r in {0,...,4}{\draw[->,shorten >=3.5pt,shorten <=3.5pt] (5-0.5*\r,-\r) -- (4.5-0.5*\r,-\r-1);}
 \node[right=2pt] at (5,0) {$x_0=a_n$};
 \node[right=2pt] at (4.5,-1) {$x_1=|x_0-w_0|$};
 \node[right=2pt] at (4,-2) {$x_2=|x_1-w_1|$};
 \node[right=3pt] at (2.5,-5) {$x_n=\Dg{a}{n}{0}$};
 \node[above=1pt] at (0,0) {$a_0$};
\end{tikzpicture}
\quad
\begin{tikzpicture}[x=0.36cm,y=0.5cm,font=\footnotesize,baseline=(current bounding box.south)]
 \fill[black!12] (0,0) rectangle (7.5,1);
 \draw[->] (0,0) -- (8,0) node[right=-1pt] {$v$};
 \draw[->] (0,0) -- (0,3.8);
 \draw[thick] (0,0)--(1,1)--(2,0)--(3,1)--(4,0)--(5,1)--(6,2)--(7,3);
 \foreach \v/\y in {0/0,1/1,2/0,3/1,4/0,5/1,6/2,7/3}{\fill (\v,\y) circle (1.5pt);}
 \foreach \v in {0,...,7}{\node[below] at (\v,0) {\scriptsize\v};}
 \node[left] at (0,1) {\scriptsize1};
 \node at (3,3.4) {$w=(2,1,1)$};
\end{tikzpicture}
\quad
\begin{tikzpicture}[x=0.36cm,y=0.5cm,font=\footnotesize,baseline=(current bounding box.south)]
 \fill[black!12] (0,0) rectangle (7.5,1);
 \draw[->] (0,0) -- (8,0) node[right=-1pt] {$v$};
 \draw[->] (0,0) -- (0,3.8);
 \draw[thick] (0,1)--(1,2)--(2,1)--(3,0)--(4,1)--(5,0)--(6,1)--(7,2);
 \foreach \v/\y in {0/1,2/1,3/0,4/1,5/0,6/1,7/2}{\fill (\v,\y) circle (1.5pt);}
 \draw[thick,fill=white] (1,2) circle (2pt);
 \foreach \v in {0,...,7}{\node[below] at (\v,0) {\scriptsize\v};}
 \node[left] at (0,1) {\scriptsize1};
 \node at (4.2,3.4) {$w=(1,3,1)$};
\end{tikzpicture}
\caption{Left: adjoining a term $a_n$, drawn for $n=5$. The right antidiagonal $w_0,\dots,w_{n-1}$
issued from $a_{n-1}$ (black) is the list of creases; the new antidiagonal (circles) is the orbit of the
point $a_n$ under the successive folds and ends at the new entry of the left diagonal. Middle and right:
the map $F_w$ for a complete and for an incomplete $w$ (Proposition~\ref{prop:complete}); the band is
$0\le F_w\le1$. For $w=(2,1,1)$ the set $\cA_w$ is $[0,5]=[0,|w|+1]$. For $w=(1,3,1)$ it is
$[0,6]\setminus\{1\}$, and the hole is the point $v=w_0$ given by the proposition.}\label{fig:fold}
\end{figure}

Thus $w$ is the right antidiagonal issued from $e_{j+I-1}$, cut at depth $I$, and $w'$ is the left
diagonal issued from $e_{j+1}$; see Figure~\ref{fig:fold}.

\begin{lemma}[Folds]\label{lem:fold}
Let $w=(w_0,\dots,w_{I-1})$ be non-negative integers and let $v\ge0$ be an integer. Then
\begin{enumerate}
\item[(a)] $|F_w(v+1)-F_w(v)|=1$;
\item[(b)] $F_w(v)\equiv v+|w|\pmod 2$;
\item[(c)] $F_w(v)\ge v-|w|$, with equality if $v\ge|w|$.
\end{enumerate}
\end{lemma}

\begin{proof}
For integers $x,c\ge0$ the difference $\varphi_c(x+1)-\varphi_c(x)$ is $1$ if $x\ge c$ and $-1$ if
$x<c$. So $\varphi_c$ maps two consecutive non-negative integers to two consecutive non-negative
integers, and (a) follows by induction on $I$. (b) holds because $|x-c|\equiv x+c\pmod2$. For (c), the
inequality follows from $|x-c|\ge x-c$; and if $v\ge|w|$ then, by induction on $r$, the point reached
before the fold at $w_r$ is $v-w_0-\dots-w_{r-1}\ge w_r$, so every fold acts on $v$ as a translation.
\end{proof}

For such $w$ let $\cA_w=\{v\in\N:F_w(v)\le1\}$, and call $w$ \emph{complete} if
\begin{equation}\label{eq:complete}
 w_r\le1+\sum_{r<i<I}w_i\qquad\text{for every }0\le r<I .
\end{equation}

\begin{proposition}[Complete folds; Muney {\cite[Theorem~20]{Mu}}]\label{prop:complete}
Let $w=(w_0,\dots,w_{I-1})$ be non-negative integers. Then $|w|\in\cA_w$, $|w|+1\in\cA_w$ and
$\cA_w\subset[0,|w|+1]$. Moreover $\cA_w=[0,|w|+1]$ if and only if $w$ is complete. If $w$ is not
complete and $r$ is the largest index at which \eqref{eq:complete} fails, then
$w_0+\dots+w_{r-1}\notin\cA_w$.
\end{proposition}

\begin{proof}
By Lemma~\ref{lem:fold}(c), $F_w(|w|)=0$, $F_w(|w|+1)=1$ and $F_w(v)\ge2$ for $v\ge|w|+2$. For
$0\le r\le I$ let $V_r$ be the set of integers $x\ge0$ with
$\varphi_{w_{I-1}}\circ\dots\circ\varphi_{w_r}(x)\le1$, so that $V_I=\{0,1\}$, $V_0=\cA_w$ and
$V_r=\varphi_{w_r}^{-1}(V_{r+1})$. Put $R_r=1+\sum_{i\ge r}w_i$. If $V_{r+1}=[0,R_{r+1}]$, then
\[
 V_r=\{x\ge0:|x-w_r|\le R_{r+1}\}=[\max(0,w_r-R_{r+1}),\,R_r].
\]
If $w$ is complete then $w_r\le R_{r+1}$ for every $r$, and descending induction gives $V_r=[0,R_r]$ for
all $r$; in particular $\cA_w=[0,|w|+1]$. If $w$ is not complete, let $r$ be the largest index with
$w_r>R_{r+1}$. Then $V_{r+1}=[0,R_{r+1}]$ by the same induction, so $0\notin V_r$. By
Lemma~\ref{lem:fold}(c), applied to $(w_0,\dots,w_{r-1})$, the first $r$ folds carry
$v=w_0+\dots+w_{r-1}$ to $0$. Hence $v\notin\cA_w$, while $v\le|w|$.
\end{proof}

\begin{remark}[Sources]\label{rem:sources}
Muney \cite{Mu} introduced the folding map for the difference triangle of an integer sequence starting
$2,3,\dots$, where the target is $\{1\}$ and all creases but the last are even; her Corollary~3 is the
inclusion $\cA_w\subset[0,|w|+1]$, and her Theorem~20 with Remark~21 is, after division by $2$, the
equivalence in Proposition~\ref{prop:complete}. Her proof is the same descending induction on preimages;
the explicit point outside $\cA_w$ is the only addition here. She observes that \eqref{eq:complete} is
Brown's criterion for complete sequences with the order of the terms prescribed. The recursion along
the right antidiagonal, and the conjecture that for the primes the admissible next terms form an
interval, are in \cite[\S5]{VG}. Lemma~\ref{lem:fold}(c) is also \cite[Lemma~6.1]{No}. In
\cite[Remark~4.5]{CHT} it is noted that the last entry of the left diagonal is a piecewise linear
function of the last term with no constant piece.
\end{remark}

\subsection{Towers}
A set $A\subset\Z$ is \emph{$2$-separated} if it contains no two consecutive integers.
For a sequence $e$, an index $m$ and a value $v$ write $e[m\mapsto v]$ for the sequence that agrees with
$e$ except that its $m$-th term is $v$.

\begin{lemma}[Separation, {\cite[Lemma~3.11]{CHT}}]\label{lem:sep}
Let $e$ be a sequence of non-negative integers, $I,j\ge0$ and $d\ge2$. Then the sets
\[
 \{v\in\N:\Dg{(e[j\mapsto v])}{I}{j}\in\{0,d\}\}\quad\text{and}\quad
 \{v\in\N:\Dg{(e[j+I\mapsto v])}{I}{j}\in\{0,d\}\}
\]
are $2$-separated. The first depends only on $e_{j+1},\dots,e_{j+I}$ and the second only on
$e_j,\dots,e_{j+I-1}$.
\end{lemma}

\begin{proof}
By Lemma~\ref{lem:corner} the first set is $F_{w'}^{-1}(\{0,d\})$ and the second is $F_w^{-1}(\{0,d\})$,
where $w'$ and $w$ depend only on the stated entries. By Lemma~\ref{lem:fold}(a) the values of a fold at
two consecutive integers differ by exactly $1$, and two elements of $\{0,d\}$ never do. This is the proof
in \cite{CHT}. In \cite{Ar} these statements are \texttt{separacao\_esq}, \texttt{separacao\_dir} and
\texttt{E\_local}.
\end{proof}

\begin{proposition}[Towers, \cite{CHT}]\label{prop:towers}
Let $n,D\ge1$. There is a finite set $\cT=\cT(n,D)$ with
\begin{equation}\label{eq:count}
 |\cT|\le 2^D\binom{n+D}{D}^2\le 2^D\Bigl(\frac{en}{D}+e\Bigr)^{2D},
\end{equation}
and for each $T\in\cT$ there are sets $S_L,S_R\subset\{0,\dots,n-1\}$ with $S_L\cup S_R=\{0,\dots,n-1\}$,
integers $I_m\ge0$, $d_m\ge2$ for $m\in S_L$ with $m+I_m\le n-1$, and integers $I'_m\ge0$, $d'_m\ge2$ for
$m\in S_R$ with $I'_m\le m$, with the following property. If $e$ is a sequence of non-negative integers
with $e_t\le D$ for all $t<n$ and $\Dg{e}{n-1}{0}\ge2$, then some $T\in\cT$ is \emph{attained} by $e$,
meaning that
\begin{equation}\label{eq:attained}
 \Dg{e}{I_m}{m}\in\{0,d_m\}\ \ (m\in S_L)\qquad\text{and}\qquad
 \Dg{e}{I'_m}{m-I'_m}\in\{0,d'_m\}\ \ (m\in S_R).
\end{equation}
\end{proposition}

\begin{proof}
Take for $\cT$ the towers of complexity $D$ for the triangle $\{(r,j):r+j\le n-1\}$
\cite[Definition~3.12]{CHT}. A tower consists of triangles with top rows
$\{(I_s,j):J_s\le j<J_s+L_s\}$ and values $d_s\ge2$, with $J_s+I_s+L_s\le n$. By
\cite[Lemmas~3.7(ii) and~3.13]{CHT}, if $e_t\le D$ for $t<n$ and $\Dg{e}{n-1}{0}\ge2$ then there is a
tower all of whose top rows are $\{0,d_s\}$-valued. By \cite[Lemma~3.14]{CHT}, for every $m<n$ some triangle $s$ of the tower contains a point $(r,j)$ with
$j=m$ or $j+r=m$; then the top row of that triangle contains $(I_s,m)$ in the first case and
$(I_s,m-I_s)$ in the second. For each $m$ fix one such $s$, and put $m\in S_L$ with $I_m=I_s$, $d_m=d_s$ in
the first case and $m\in S_R$ with $I'_m=I_s$, $d'_m=d_s$ in the second. The bound
$m+I_m\le n-1$ follows from $m<J_s+L_s$. The count \eqref{eq:count} is \cite[Lemma~4.4]{CHT} summed over
the length of the tower. In \cite{Ar} these statements are \texttt{heranca\_le},
\texttt{existe\_torre\_atingida}, \texttt{torre\_sombra\_grande}, \texttt{contagem\_torres\_nat} and
\texttt{contagem\_torres\_real}, and the sets $S_L,S_R$ are those in the proof of
\texttt{lema\_4\_3\_geral}.
\end{proof}

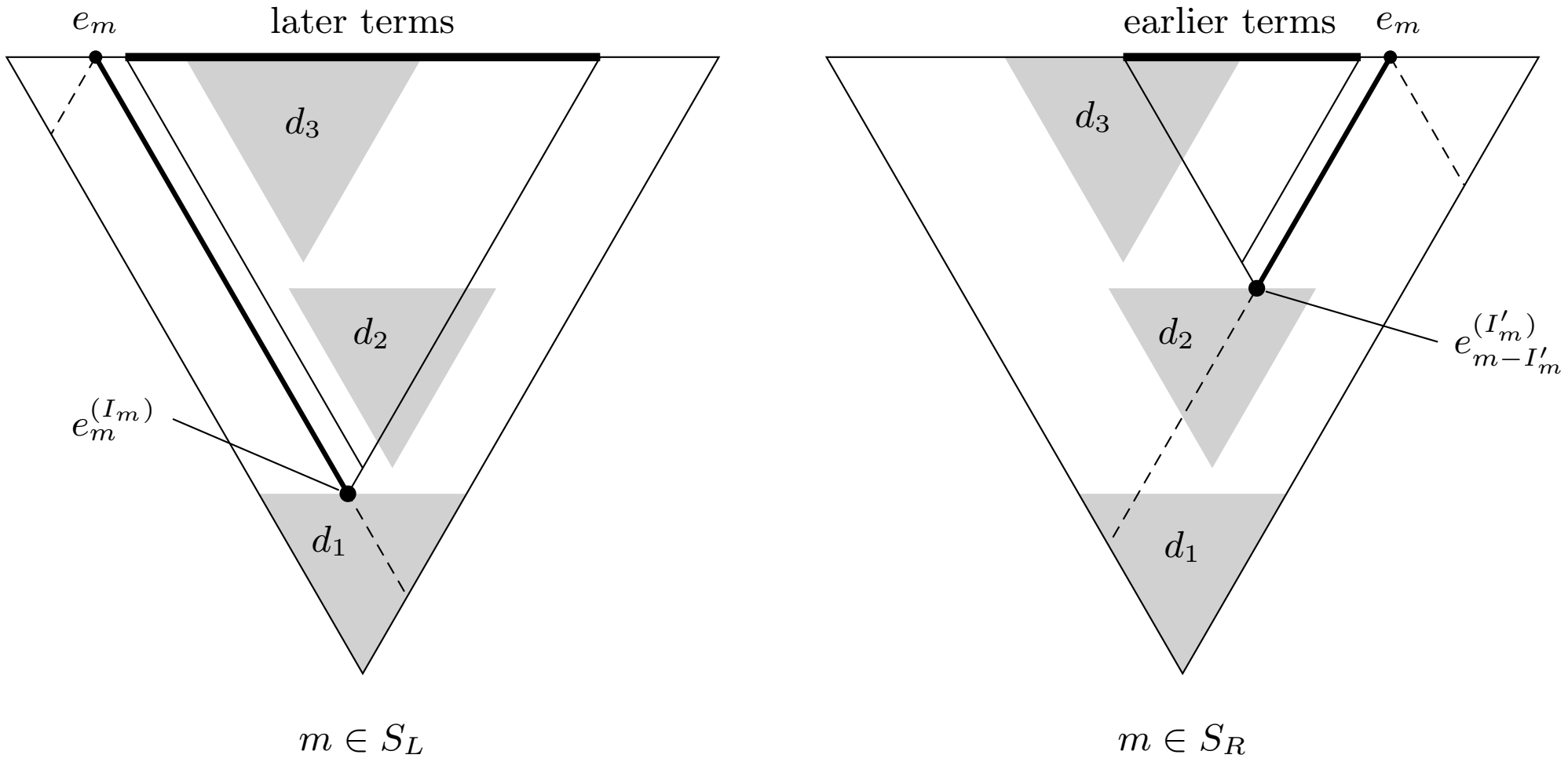
\begin{figure}[t]
\centering
\begin{tikzpicture}[x=0.25cm,y=0.25cm,font=\footnotesize]
 \def\gp#1#2{({#2+0.5*#1},{-0.866*#1})}
 \fill[black!18] \gp{17}{0} -- \gp{17}{7} -- \gp{24}{0} -- cycle;
 \fill[black!18] \gp{9}{5} -- \gp{9}{12} -- \gp{16}{5} -- cycle;
 \fill[black!18] \gp{0}{6} -- \gp{0}{14} -- \gp{8}{6} -- cycle;
 \draw \gp{0}{0} -- \gp{0}{24} -- \gp{24}{0} -- cycle;
 \draw[densely dashed] \gp{0}{3} -- \gp{21}{3};
 \draw[densely dashed] \gp{0}{3} -- \gp{3}{0};
 \draw[thin] \gp{0}{20} -- \gp{17}{3};
 \draw \gp{0}{4} -- \gp{16}{4};
 \draw[very thick] \gp{0}{3} -- \gp{17}{3};
 \draw[line width=2pt] \gp{0}{4} -- \gp{0}{20};
 \fill \gp{0}{3} circle (1.6pt);
 \fill \gp{17}{3} circle (2pt);
 \node[above=2pt] at (3,0) {$e_m$};
 \node[above=2pt] at (12,0) {later terms};
 \node[anchor=east] (L) at (5.6,-12.2) {$\Dg{e}{I_m}{m}$};
 \draw[thin] (L.east) -- (11.2,-14.6);
 \node at (12,-23) {$m\in S_L$};
 \node at (10.9,-16.3) {$d_1$};
 \node at (12.3,-9.3) {$d_2$};
 \node at (10,-2.2) {$d_3$};
\end{tikzpicture}
\qquad
\begin{tikzpicture}[x=0.25cm,y=0.25cm,font=\footnotesize]
 \def\gp#1#2{({#2+0.5*#1},{-0.866*#1})}
 \fill[black!18] \gp{17}{0} -- \gp{17}{7} -- \gp{24}{0} -- cycle;
 \fill[black!18] \gp{9}{5} -- \gp{9}{12} -- \gp{16}{5} -- cycle;
 \fill[black!18] \gp{0}{6} -- \gp{0}{14} -- \gp{8}{6} -- cycle;
 \draw \gp{0}{0} -- \gp{0}{24} -- \gp{24}{0} -- cycle;
 \draw[densely dashed] \gp{0}{19} -- \gp{19}{0};
 \draw[densely dashed] \gp{0}{19} -- \gp{5}{19};
 \draw[thin] \gp{0}{10} -- \gp{9}{10};
 \draw \gp{0}{18} -- \gp{8}{10};
 \draw[very thick] \gp{0}{19} -- \gp{9}{10};
 \draw[line width=2pt] \gp{0}{10} -- \gp{0}{18};
 \fill \gp{0}{19} circle (1.6pt);
 \fill \gp{9}{10} circle (2pt);
 \node[above=2pt] at (19.3,0) {$e_m$};
 \node[above=2pt] at (13.6,0) {earlier terms};
 \node[anchor=west] (R) at (20.6,-9.6) {$\Dg{e}{I'_m}{m-I'_m}$};
 \draw[thin] (R.west) -- (14.8,-7.9);
 \node at (12,-23) {$m\in S_R$};
 \node at (12,-16.5) {$d_1$};
 \node at (11.8,-9.3) {$d_2$};
 \node at (9,-2) {$d_3$};
\end{tikzpicture}
\caption{Towers and the two kinds of fold (compare \cite[Figures~5 and~6]{CHT}). Shaded: a tower of
three triangles; the tower is attained when the triangle marked $d_s$ is $\{0,d_s\}$-valued. Dashed: the
left diagonal and the right antidiagonal issued from an index $m$ of the top row. Together they separate
the bottom vertex from the rest of the top row, so one of them meets the tower. Left ($m\in S_L$): the
left diagonal of $m$ meets the top row of a triangle of the tower, at depth $I_m$ (black point). The
entry there is $F_{w'}(e_m)$: the thick line is the orbit of $e_m$ under the folds, the thin line next to
it carries the creases $w'$, and these are functions of the later terms $e_{m+1},\dots,e_{m+I_m}$ (heavy
segment). Right ($m\in S_R$): the right antidiagonal of $m$ meets such a top row at depth $I'_m$, and the
creases are functions of the earlier terms $e_{m-I'_m},\dots,e_{m-1}$.}\label{fig:rays}
\end{figure}

In the picture of Section~\ref{sec:picture}, each index $m$ of the top row sends two rays into the
triangle, its left diagonal $\{(r,m)\}$ and its right antidiagonal $\{(r,m-r)\}$, and together they
separate the bottom vertex from the rest of the top row (Figure~\ref{fig:rays}). A tower contains a path from the bottom vertex to the top
row, so it meets one of the two rays \cite[Lemma~3.14]{CHT}. If it meets the left diagonal of $m$, at
depth $I_m$, then by Lemma~\ref{lem:corner} the entry found there is a fold of $e_m$ whose creases
$w'_r=\Dg{e}{r}{m+1}$ are read from $e_{m+1},\dots,e_{m+I_m}$: this is the case $m\in S_L$. If it meets
the right antidiagonal, at depth $I'_m$, the entry is a fold of $e_m$ with creases read from
$e_{m-I'_m},\dots,e_{m-1}$: this is the case $m\in S_R$. Condition \eqref{eq:attained} says that each of
these $n$ folds lands in a two-point set $\{0,d\}$ with $d\ge2$.

\section{A weighted tower lemma}\label{sec:weighted}

In \cite[Lemma~4.3]{CHT} every index $i$ contributes a factor $\rho_i^{1/2}$, where $\rho_i$ bounds the
probability that the independent variable $a_i$ lies in a $2$-separated set. In a sieve model the
corresponding conditional bound, required for every value of the conditioning variables, is governed by
the worst position on the wheel and is too weak at Granville's sieve level. The following version only
needs the bound on events $\Gamma_i$, and only for a positive proportion of indices.

The lemma uses two filtrations because there are two kinds of fold (Figure~\ref{fig:rays}). For $m\in S_L$ the creases of the
fold applied to $X_m$ are functions of later terms, so one conditions on $\Fl_m$, which contains them;
for $m\in S_R$ they are functions of earlier terms, and one conditions on $\Fr_m$. No single filtration
serves both, and an index is only known to be folded from one of the two sides. This is why $2K$ good
indices give $\rho^K$ and not $\rho^{2K}$, as in the exponent $\frac12$ of \cite[Lemma~4.3]{CHT}.

Let $X_0,\dots,X_{n-1}$ be $\N$-valued random variables on a probability space. A \emph{random set
measurable with respect to a $\sigma$-algebra $\cF$} is a map $\omega\mapsto A(\omega)\subset\Z$ with
$\{\omega:v\in A(\omega)\}\in\cF$ for every $v$.

\begin{lemma}\label{lem:weighted}
Let $\Fl_0\supset\Fl_1\supset\dots\supset\Fl_{n-1}$ and $\Fr_0\subset\Fr_1\subset\dots\subset\Fr_{n-1}$ be
$\sigma$-algebras such that $X_t$ is $\Fl_m$-measurable for $t>m$ and $\Fr_m$-measurable for $t<m$. Let
$\rho\in(0,1]$ and let $\Gl_m\in\Fl_m$, $\Gr_m\in\Fr_m$ be events such that, for every $m<n$,
\begin{align}
 \P(X_m\in A\mid\Fl_m)&\le\rho\quad\text{a.s. on }\Gl_m \label{eq:escL}\\
 \P(X_m\in A'\mid\Fr_m)&\le\rho\quad\text{a.s. on }\Gr_m \label{eq:escR}
\end{align}
for every $2$-separated random set $A$ measurable with respect to $\Fl_m$ and every $2$-separated random
set $A'$ measurable with respect to $\Fr_m$. Let $\cJ=\{m<n:\Gl_m\cap\Gr_m\text{ occurs}\}$.
Then for every $T\in\cT(n,D)$ and every integer $K\ge0$,
\[
 \P\bigl(T\text{ is attained by }X,\ |\cJ|\ge2K\bigr)\le2\rho^K .
\]
\end{lemma}

\begin{proof}
Fix $T$ and let $S_L,S_R,I_m,d_m,I'_m,d'_m$ be as in Proposition~\ref{prop:towers}. For $m\in S_L$ let
\[
 A_m=\{v\in\N:\Dg{(X[m\mapsto v])}{I_m}{m}\in\{0,d_m\}\}.
\]
By Lemma~\ref{lem:sep}, $A_m$ is $2$-separated and is a function of $X_{m+1},\dots,X_{m+I_m}$, hence
measurable with respect to $\Fl_m$ because $m+I_m\le n-1$. If $T$ is attained then $X_m\in A_m$ for all
$m\in S_L$. Put
\[
 Z_m=\one[X_m\in A_m]\,\rho^{-\one[\Gl_m]}\quad(m\in S_L),\qquad V_m=\prod_{m'\in S_L,\ m'\ge m}Z_{m'}\quad(0\le m\le n),
\]
so $V_n=1$ and $0\le V_m\le\rho^{-n}$. We claim $\E V_m\le\E V_{m+1}$. If $m\notin S_L$ then $V_m=V_{m+1}$.
If $m\in S_L$, then $V_{m+1}$ is $\Fl_m$-measurable: for $m'>m$ the variable $X_{m'}$, the set $A_{m'}$
and the event $\Gl_{m'}\in\Fl_{m'}\subset\Fl_m$ are. Therefore
\[
 \E V_m=\E\bigl[V_{m+1}\,\rho^{-\one[\Gl_m]}\,\P(X_m\in A_m\mid\Fl_m)\bigr]\le\E V_{m+1},
\]
since by \eqref{eq:escL} the conditional probability is at most $\rho$ on $\Gl_m$ and at most $1$
elsewhere. Hence $\E V_0\le1$, that is,
\[
 \E\bigl[\one[X_m\in A_m\ \forall m\in S_L]\cdot\rho^{-|\{m\in S_L:\Gl_m\}|}\bigr]\le1 .
\]
By Markov's inequality, $\P(T\text{ attained},\ |\{m\in S_L:\Gl_m\}|\ge K)\le\rho^K$. The same argument
with $A'_m=\{v:\Dg{(X[m\mapsto v])}{I'_m}{m-I'_m}\in\{0,d'_m\}\}$, which is a function of
$X_{m-I'_m},\dots,X_{m-1}$, peeling the largest index first and using \eqref{eq:escR}, gives
$\P(T\text{ attained},\ |\{m\in S_R:\Gr_m\}|\ge K)\le\rho^K$. Finally $S_L\cup S_R=\{0,\dots,n-1\}$, so
$|S_L\cap\cJ|+|S_R\cap\cJ|\ge|\cJ|$; on $\{|\cJ|\ge2K\}$ one of the two counts is at least $K$, and
$S_L\cap\cJ\subset\{m\in S_L:\Gl_m\}$, $S_R\cap\cJ\subset\{m\in S_R:\Gr_m\}$.
\end{proof}

\section{Conditional laws in a fixed random set}\label{sec:laws}

We return to the setting of Section~1.2 and put
\[
 \Fr_i=\sigma(\tau_0,\dots,\tau_i),\qquad \Fl_i=\sigma(\tau_{i+1},\tau_{i+2},\dots).
\]
These are respectively increasing and decreasing in $i$; $X_t$ is a function of $(\tau_t,\tau_{t+1})$, so
it is $\Fr_i$-measurable for $t<i$ and $\Fl_i$-measurable for $t>i$.

\begin{lemma}[Forward law]\label{lem:forward}
For $i\ge0$ and $j<a$, on the event $\{\tau_i=j\}$,
\[
 \P(\tau_{i+1}=a\mid\Fr_i)=q_a\prod_{j<l<a}(1-q_l).
\]
\end{lemma}

\begin{proof}
An atom $\{\tau_0=j_0,\dots,\tau_i=j_i=j\}$ of $\Fr_i$ belongs to $\sigma(\xi_l:l\le j)$, and on it
$\{\tau_{i+1}=a\}=\{\xi_l=0\ (j<l<a),\ \xi_a=1\}$, which is independent of $\sigma(\xi_l:l\le j)$.
\end{proof}

\begin{lemma}[Backward law]\label{lem:backward}
For $i\ge0$ and $b<j$, on the event $\{\tau_{i+1}=j\}$,
\[
 \P(\tau_i=b\mid\Fl_i)=q_b\prod_{b<l<j}(1-q_l)\cdot\frac{\P(N_b=i)}{\P(N_j=i+1)} .
\]
\end{lemma}

\begin{proof}
On $\{\tau_{i+1}=j\}$, for each $k\ge1$ the index $\tau_{i+1+k}$ is the $k$-th index $l>j$ with $\xi_l=1$.
Hence every event of $\Fl_i$ coincides on $\{\tau_{i+1}=j\}$ with an event
$\Phi\in\sigma(\xi_l:l>j)$. Since $\{\tau_{i+1}=j\}=\{\xi_j=1,\ N_j=i+1\}$ and
$\{\tau_i=b,\ \tau_{i+1}=j\}=\{N_b=i,\ \xi_b=1,\ \xi_l=0\ (b<l<j),\ \xi_j=1\}$, independence gives
\begin{align*}
 \P(\tau_i=b,\ \tau_{i+1}=j,\ \Phi)&=\P(N_b=i)\,q_b\prod_{b<l<j}(1-q_l)\,q_j\,\P(\Phi),\\
 \P(\tau_{i+1}=j,\ \Phi)&=\P(N_j=i+1)\,q_j\,\P(\Phi),
\end{align*}
and the quotient is the claim.
\end{proof}

Thus, given the future, the law of the last gap depends on the future only through $\tau_{i+1}$, and it
differs from the time-reversed forward law by the factor $\P(N_b=i)/\P(N_j=i+1)$.

\section{Poisson-binomial estimates}\label{sec:pb}

Let $N=\sum_{l=1}^M\xi_l$ with independent $\xi_l\sim\mathrm{Bernoulli}(q_l)$, $q_l\in(0,\tfrac12]$, and put
$\mu=\E N$, $u_k=\P(N=k)$. We use the following standard facts.
\begin{itemize}
\item[(a)] $(u_k)$ is log-concave: $u_k^2\ge u_{k-1}u_{k+1}$, and $u_k>0$ for $0\le k\le M$. (The generating
polynomial $\prod_l(1-q_l+q_lx)$ has only real roots; apply Newton's inequalities
\cite[Theorem~51]{HLP}.) Consequently $u_{k+1}/u_k$ is non-increasing in $k$.
\item[(b)] For $t\ge0$ \cite[Theorems~2.1 and~2.8]{JLR}:
\begin{equation}\label{eq:chernoff}
 \P(N\le\mu-t)\le e^{-t^2/(2\mu)},\qquad \P(N\ge a)\le e^{-\mu\,\phi(a/\mu)}\ \ (a\ge\mu),\quad\phi(x)=x\log x-x+1.
\end{equation}
\end{itemize}

\begin{lemma}\label{lem:pb}
\textup{(i)} $(k+1)\,u_{k+1}\le2\mu\,u_k$ for all $k\ge0$.

\textup{(ii)} If $1\le k\le\tfrac85\mu-4\sqrt\mu$, then $k\le M$ and $u_{k-1}\le10\,u_k$.
\end{lemma}

\begin{proof}
(i) Let $N^{(l)}=N-\xi_l$. Then $(k+1)u_{k+1}=\E[N\one_{N=k+1}]=\sum_lq_l\P(N^{(l)}=k)$ and
$u_k\ge(1-q_l)\P(N^{(l)}=k)\ge\tfrac12\P(N^{(l)}=k)$.

(ii) Let $\xi'_l$ be independent Bernoulli variables with parameters $q'_l=4q_l/(1+3q_l)$ and
$N'=\sum_l\xi'_l$, $u'_k=\P(N'=k)$. Since $q'_l/(1-q'_l)=4q_l/(1-q_l)$ one has
$u'_k=4^ku_k/\prod_l(1+3q_l)$. Moreover $\mu'=\E N'\ge\tfrac85\mu$ because $q_l\le\tfrac12$, and
$\operatorname{Var}N'\le\mu'\le4\mu$. As $\mu'-k\ge4\sqrt\mu$, Chebyshev's inequality gives
$\P(N'<k)\le\mu'/(\mu'-k)^2\le\tfrac14$; in particular $k\le M$. Let $r=u'_k/u'_{k-1}$. If $r<1$ then, by log-concavity of $(u'_k)$,
$u'_t\le u'_{k-1}r^{t-k+1}$ for $t\ge k$, so $\tfrac34\le\P(N'\ge k)\le r/(1-r)$ and $r\ge\tfrac37$. Thus
$r\ge\tfrac37$ in all cases and $u_{k-1}/u_k=4/r\le\tfrac{28}{3}$.
\end{proof}

\begin{lemma}[Ratio]\label{lem:ratio}
Let $b<j$ and $i\ge1$, and put $\nu=\mu_j-\mu_b$. Assume
\[
 \tfrac34\mu_j\le i+1\le\tfrac54\mu_j\qquad\text{and}\qquad \mu_b\ge\max(400,10\nu).
\]
Then
\[
 \frac{\P(N_b=i)}{\P(N_j=i+1)}\ \ge\ \frac1{3+e^{9\nu}} .
\]
\end{lemma}

\begin{proof}
Let $u_k=\P(N_b=k)$ and $\Sigma=N_j-N_b=\sum_{b\le l<j}\xi_l$, which is independent of $N_b$ with
$\E\Sigma=\nu$. Then $\P(N_j=i+1)=\sum_{t\ge0}u_{i+1-t}\,\P(\Sigma=t)$. By Lemma~\ref{lem:pb}(i),
$u_{i+1}\le\frac{2\mu_b}{i+1}u_i\le\frac{2\mu_j}{i+1}u_i\le\frac83u_i$. Next,
$i\le\frac54(\mu_b+\nu)-1\le\frac85\mu_b-4\sqrt{\mu_b}$, because
$0.35\mu_b-4\sqrt{\mu_b}\ge0.15\mu_b\ge1.5\nu$ for $\mu_b\ge\max(400,10\nu)$; so Lemma~\ref{lem:pb}(ii)
gives $u_{i-1}\le10u_i$ and $u_i>0$. Since $u_{k-1}/u_k$ is non-decreasing in $k$, we get
$u_{i+1-t}\le10^{t-1}u_i$ for all $t\ge1$. Hence
\[
 \P(N_j=i+1)\le u_i\Bigl(\tfrac83+\E\,10^{\Sigma}\Bigr)=u_i\Bigl(\tfrac83+\prod_{b\le l<j}(1+9q_l)\Bigr)\le u_i\,(3+e^{9\nu}).\qedhere
\]
\end{proof}

\begin{lemma}[Typical positions]\label{lem:typical}
For every $i\ge0$,
\[
 \P\bigl(\tfrac34\mu_{\tau_{i+1}}\le i+1\le\tfrac54\mu_{\tau_{i+1}}\text{ fails}\bigr)\le2e^{-(i+1)/44}.
\]
\end{lemma}

\begin{proof}
Let $j^+=\max\{j:\frac54\mu_j<i+1\}$. If $i+1>\frac54\mu_{\tau_{i+1}}$ then $\tau_{i+1}\le j^+$, so
$N_{j^+}\ge N_{\tau_{i+1}}=i+1>\frac54\mu_{j^+}$. With $a=i+1$ and $x=a/\mu_{j^+}\ge\frac54$ we have
$\mu_{j^+}\phi(x)=a(\log x-1+1/x)\ge a(\log\frac54-\frac15)\ge a/44$, since $\log x-1+1/x$ is increasing
for $x\ge1$; by \eqref{eq:chernoff} this event has probability at most $e^{-(i+1)/44}$. Let
$j^-=\min\{j:\frac34\mu_j>i+1\}$. If $i+1<\frac34\mu_{\tau_{i+1}}$ then $\tau_{i+1}\ge j^-$, so
$N_{j^-}\le i+1<\frac34\mu_{j^-}$, which by \eqref{eq:chernoff} has probability at most
$e^{-\mu_{j^-}/32}\le e^{-(i+1)/24}$.
\end{proof}

\section{Good indices}\label{sec:good}

Assume (H1) and (H3), fix $n$ large, and write $q_*=q_*(n)$, $q^*=q^*(n)$, $W=W_n$, $V=2W+1$,
\[
 L_0=\log(32\Lambda/\kappa),\qquad L_2=L_0+1,\qquad C_n=\{j:\tfrac n3\le\mu_j\le\tfrac{3n}2\}.
\]
Since $Wq_*\le L_0+q_*$, we have $(W+1)q_*\le L_2$, hence
\begin{equation}\label{eq:Wq}
 Wq^*\le\Lambda L_2,\quad Vq^*\le2\Lambda L_2,\quad (2W+3)\,q^*\le3\Lambda L_2,\quad (1-q_*)^W\le e^{-L_0}=\frac{\kappa}{32\Lambda}.
\end{equation}

\begin{lemma}[Windows]\label{lem:windows}
If $n\ge100\Lambda L_2$ and $j\in C_n$, then every $l$ with $|l-j|\le2W+3$ lies in $J_n$.
\end{lemma}

\begin{proof}
Suppose some $l\in[j-2W-3,j)$ has $\mu_l<n/4$ and take the largest such $l$. The indices strictly between
$l$ and $j$ lie in $J_n$, so $\mu_j\le\mu_l+\tfrac12+(2W+2)q^*<\tfrac n4+\tfrac12+3\Lambda L_2<\tfrac n3$, a
contradiction. Suppose some $l\in(j,j+2W+3]$ has $\mu_l>2n$ and take the smallest; then the indices in
$[j,l)$ lie in $J_n$ and $\mu_l\le\mu_j+(2W+3)q^*\le\tfrac{3n}2+3\Lambda L_2<2n$, a contradiction.
\end{proof}

For $n/2\le i<n$ define
\begin{align*}
 \Gr_i&=\{\tau_i\in C_n\text{ and }\tau_i\text{ is forward $W$-good}\},\\
 \Gl_i&=\{\tau_{i+1}\in C_n,\ \tau_{i+1}\text{ is backward $V$-good, and }
 \tfrac34\mu_{\tau_{i+1}}\le i+1\le\tfrac54\mu_{\tau_{i+1}}\},
\end{align*}
and $\Gr_i=\Gl_i=\emptyset$ for $i<n/2$. Then $\Gr_i\in\Fr_i$ and $\Gl_i\in\Fl_i$. Let
\[
 c_0=\frac{e^{-4\Lambda L_2}}{3+e^{18\Lambda L_2}},\qquad \rho_n=1-c_0\,q_*(n).
\]

\begin{proposition}[Escape]\label{prop:escape}
For all large $n$ and all $i<n$, \eqref{eq:escL} and \eqref{eq:escR} hold with $\rho=\rho_n$.
\end{proposition}

\begin{proof}
Let $n/2\le i<n$. We use $1-x\ge e^{-2x}$ for $0\le x\le\frac12$.

\emph{Forward.} On $\Gr_i$ let $j=\tau_i$ and let $a$ be a twin start with $j<a$, $a+1\le j+W$. By
Lemma~\ref{lem:windows} the indices in $(j,a+1]$ lie in $J_n$, so by Lemma~\ref{lem:forward} each of
$\P(\tau_{i+1}=a\mid\Fr_i)$ and $\P(\tau_{i+1}=a+1\mid\Fr_i)$ is at least
$q_*(1-q^*)^{W}\ge q_*e^{-2\Lambda L_2}\ge c_0q_*$. The corresponding values of $X_i$ are
$(s_a-s_j)/2-1$ and $(s_{a+1}-s_j)/2-1$, which are consecutive integers determined by $\tau_i$. A
$2$-separated set misses one of them, which gives \eqref{eq:escR}.

\emph{Backward.} On $\Gl_i$ let $j=\tau_{i+1}$ and let $b$ be a twin start with $j-V\le b$, $b+1<j$. The
indices in $[b,j]$ lie in $J_n$. For $b'\in\{b,b+1\}$, Lemma~\ref{lem:backward} gives
\[
 \P(\tau_i=b'\mid\Fl_i)\ge q_*(1-q^*)^{V}\,\frac{\P(N_{b'}=i)}{\P(N_j=i+1)} .
\]
Here $(1-q^*)^V\ge e^{-2Vq^*}\ge e^{-4\Lambda L_2}$ and $\nu=\mu_j-\mu_{b'}\le Vq^*\le2\Lambda L_2$, while
$\mu_{b'}\ge n/4\ge\max(400,10\nu)$ for large $n$. By Lemma~\ref{lem:ratio} the last factor is at least
$1/(3+e^{18\Lambda L_2})$. So both conditional probabilities are at least $c_0q_*$, the two values
$(s_j-s_b)/2-1$ and $(s_j-s_{b+1})/2-1$ of $X_i$ are consecutive and determined by $\tau_{i+1}$, and
\eqref{eq:escL} follows.
\end{proof}

\begin{figure}[t]
\centering
\begin{tikzpicture}[x=0.5cm,y=0.5cm,font=\footnotesize,baseline=(current bounding box.center)]
 \draw (-2.6,0) -- (12.6,0);
 \foreach \t in {-2,...,12} \draw (\t,-0.13) -- (\t,0.13);
 \foreach \t in {2,5,6,9,11} \draw[fill=white] (\t,0) circle (2.2pt);
 \foreach \t in {-2,0} \fill (\t,0) circle (2.4pt);
 \draw[->,shorten <=3pt,shorten >=3pt] (0,0) to[bend left=40] (5,0);
 \draw[->,shorten <=3pt,shorten >=3pt] (0,0) to[bend left=52] (6,0);
 \node[below=3pt] at (0,0) {$g_i=s_j$};
 \node[below=3pt] at (4.9,0) {$s_a$};
 \node[below=3pt] at (6.5,0) {$s_{a+1}$};
 \node[anchor=west] at (5.4,1.75) {$X_i=v$ or $v+1$};
 \draw[decorate,decoration={brace,mirror,amplitude=4pt}] (1.7,-1.45) -- (9.3,-1.45)
   node[midway,below=4pt] {the next $W$ survivors};
 \node[anchor=east] at (-2.9,0) {(a)};
 \begin{scope}[yshift=-2.6cm]
 \draw (-2.6,0) -- (12.6,0);
 \foreach \t in {-2,...,12} \draw (\t,-0.13) -- (\t,0.13);
 \foreach \t in {-1,1,4,5,8} \draw[fill=white] (\t,0) circle (2.2pt);
 \foreach \t in {10,12} \fill (\t,0) circle (2.4pt);
 \draw[->,shorten <=3pt,shorten >=3pt] (10,0) to[bend right=40] (5,0);
 \draw[->,shorten <=3pt,shorten >=3pt] (10,0) to[bend right=52] (4,0);
 \node[below=3pt] at (10.4,0) {$g_{i+1}=s_j$};
 \node[below=3pt] at (3.9,0) {$s_b$};
 \node[below=3pt] at (5.5,0) {$s_{b+1}$};
 \node[anchor=east] at (4.6,1.75) {$X_i=v+1$ or $v$};
 \draw[decorate,decoration={brace,mirror,amplitude=4pt}] (-1.3,-1.45) -- (8.3,-1.45)
   node[midway,below=4pt] {the preceding $V$ survivors};
 \node[anchor=east] at (-2.9,0) {(b)};
 \end{scope}
\end{tikzpicture}
\qquad
\begin{tikzpicture}[x=0.42cm,y=0.55cm,font=\footnotesize,baseline=(current bounding box.center)]
 \fill[black!12] (3.55,-0.25) rectangle (5.45,4.4);
 \draw[->] (0,0) -- (9.9,0) node[right=-1pt] {$X_i$};
 \draw[->] (0,0) -- (0,4.8);
 \draw[densely dotted] (0,2) -- (9.5,2);
 \node[left] at (0,2) {$d$};
 \node[left] at (0,0) {$0$};
 \draw[thick] (0,1)--(1,2)--(2,1)--(3,0)--(4,1)--(5,0)--(6,1)--(7,2)--(8,3)--(9,4);
 \foreach \v/\y in {1/2,3/0,5/0,7/2}{\fill (\v,\y) circle (1.9pt);}
 \foreach \v/\y in {0/1,2/1,4/1,6/1,8/3,9/4}{\draw[thick,fill=white] (\v,\y) circle (1.7pt);}
 \node[below=2pt] at (3.9,0) {$v$};
 \node[below=2pt] at (5.4,0) {$v{+}1$};
 \node at (4.5,-1.6) {(c)};
\end{tikzpicture}
\caption{The escape of Proposition~\ref{prop:escape}. Ticks are consecutive odd integers, circles are
survivors and black points are elements of $\cG$. (a) On $\Gr_i$ the elements up to $g_i=s_j$ are given, and
the next $W$ survivors contain a pair $s_a$, $s_{a+1}=s_a+2$. The next element is $s_a$ with
conditional probability at least $c_0q_*$, and likewise $s_{a+1}$; the two corresponding values of $X_i$
are consecutive integers $v$, $v+1$. (b) On $\Gl_i$ the elements from $g_{i+1}=s_j$ on are given, and such
a pair lies among the preceding $V$ survivors. (c) A composition of folds sends $v$ and $v+1$ to values
that differ by $1$ (Lemma~\ref{lem:fold}(a)), so at most one of them lies in the preimage of
$\{0,d\}$ (black points); drawn for $w=(1,3,1)$, $d=2$ and $v=4$.}\label{fig:escape}
\end{figure}
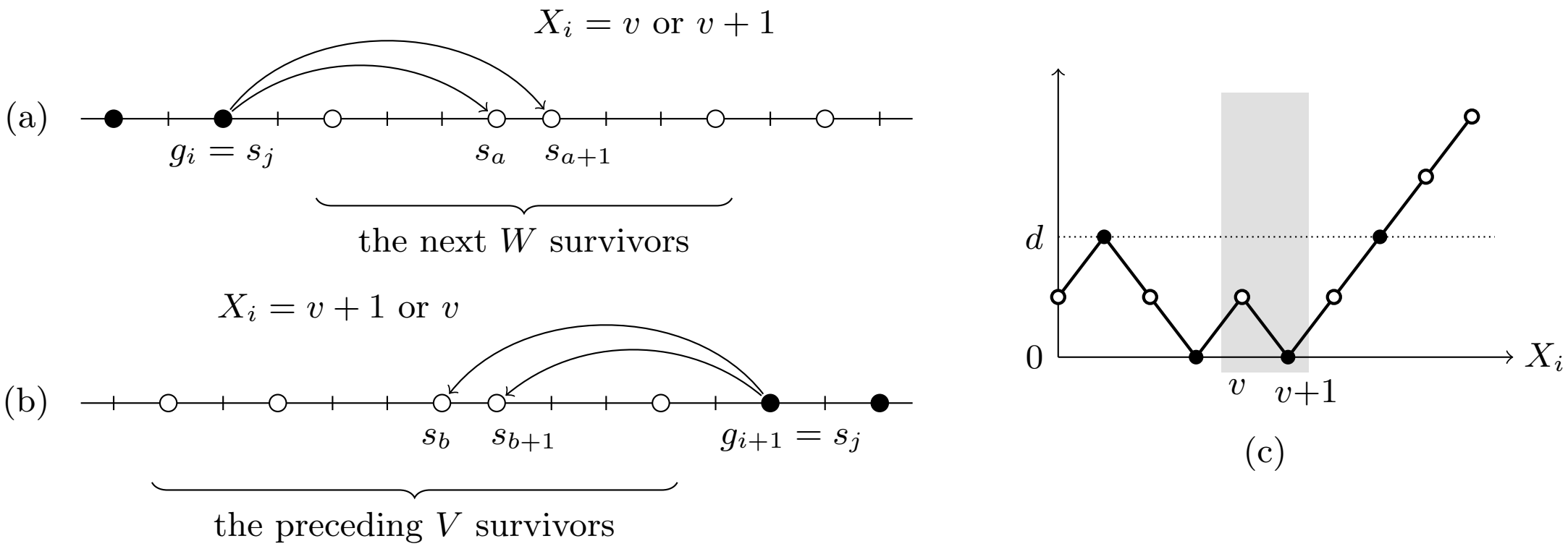

In the language of Section~\ref{sec:folding} (Figure~\ref{fig:escape}): on $\Gr_i$, respectively
$\Gl_i$, the point $X_i$ has two
adjacent positions on the half-line, each of conditional probability at least $c_0q_*$, and by
Lemma~\ref{lem:fold}(a) no composition of folds sends two adjacent points into a set $\{0,d\}$ with
$d\ge2$. The pair of survivors at distance $2$ is what provides the two adjacent positions; a wheel
position without such a pair within reach is one where the point may be confined to a $2$-separated set,
and the lemma of Section~\ref{sec:weighted} is built to ignore those.

\begin{proposition}[Counting]\label{prop:count}
Let $\cJ_n=\{i<n:\Gl_i\cap\Gr_i\}$. For all large $n$,
\[
 \P\Bigl(|\cJ_n|<\frac{\kappa n}{32\Lambda}\Bigr)\le94\,e^{-\kappa n/(130\Lambda)} .
\]
\end{proposition}

\begin{proof}
Write $j_1=j_1(n)$, $j_2=j_2(n)$; then $\mu_{j_1}\in[\frac{5n}8,\frac{5n}8+\frac12]$ and
$\mu_{j_2}\in[\frac{7n}8,\frac{7n}8+\frac12]$, and $[j_1,j_2)\subset C_n$.

\emph{Step 1.} Let $\Omega_1=\{N_{j_1}\ge n/2,\ N_{j_2}\le n-1\}$. By \eqref{eq:chernoff},
$\P(\Omega_1^c)\le2e^{-n/130}$ for large $n$. On $\Omega_1$, if $j\in[j_1,j_2)$ and $\xi_j=1$ then
$j=\tau_i$ with $i=N_j\in[n/2,n-2]$.

\emph{Step 2.} Let $\cK=\{j\in[j_1,j_2):j\text{ is $W$-good and }\xi_j=1\}$. Goodness is a property of $S$,
not of $\cG$, so $|\cK|$ is a sum of independent indicators. By (H3) and (H1) its mean is at least
$\kappa(j_2-j_1)q_*\ge\frac\kappa\Lambda(\mu_{j_2}-\mu_{j_1})\ge\frac{\kappa n}{5\Lambda}$, and by
\eqref{eq:chernoff}, $\P(|\cK|<\frac{\kappa n}{10\Lambda})\le e^{-\kappa n/(40\Lambda)}$.

\emph{Step 3.} For $n/2\le i<n$ let $B_i=\{\tau_i\in C_n,\ \tau_{i+1}>\tau_i+W+1\}$ (more than $W$
survivors are skipped). By Lemmas~\ref{lem:forward} and~\ref{lem:windows} and \eqref{eq:Wq},
$\P(B_i\mid\Fr_i)\le(1-q_*)^{W+1}\le\beta:=\frac{\kappa}{32\Lambda}$, and $B_i\in\Fr_{i+1}$. There are at
most $m=\lceil n/2\rceil$ such $i$; conditioning successively on $\Fr_i$ for decreasing $i$ gives
$\E\exp(\theta\sum_i\one_{B_i})\le(1+\beta(e^\theta-1))^m$ for $\theta\ge0$, so $\sum_i\one_{B_i}$ satisfies the upper bound in \eqref{eq:chernoff} with
$\mu$ replaced by $\beta m$; as $2\beta n\ge3\beta m$ and $\phi(3)>1$,
$\P(\sum_i\one_{B_i}>2\beta n)\le e^{-\beta m}\le e^{-\kappa n/(64\Lambda)}$.

\emph{Step 4.} By Lemma~\ref{lem:typical}, the probability that the typicality condition fails for some
$i\in[n/2,n)$ is at most $\sum_{i\ge n/2}2e^{-(i+1)/44}\le90e^{-n/88}$.

\emph{Step 5.} On the intersection of the four good events, let $j\in\cK$ and $i=N_j$. Then
$\tau_i=j\in C_n$ is forward $W$-good, so $\Gr_i$ holds. If moreover $B_i$ fails, then
$j'=\tau_{i+1}\le j+W+1$; a twin start $b$ with $j-W\le b$ and $b+1<j$ satisfies $j'-V\le b$ and
$b+1<j'$, so $j'$ is backward $V$-good; $\mu_{j'}\le\mu_j+(W+1)q^*\le\frac{3n}2$, so $j'\in C_n$; and
$\tau_{i+1}$ is typical. Hence $\Gl_i$ holds and $i\in\cJ_n$. Distinct $j\in\cK$ give distinct $i$, so
\[
 |\cJ_n|\ge|\cK|-\sum_i\one_{B_i}\ge\frac{\kappa n}{10\Lambda}-\frac{\kappa n}{16\Lambda}\ge\frac{\kappa n}{32\Lambda}.
\]
The four failure probabilities add up to at most $94e^{-\kappa n/(130\Lambda)}$.
\end{proof}

\section{Proof of Theorem~\ref{thm:abstract}}\label{sec:proof1}

Let $n$ be large, $D=D_n$, $K=\lfloor\kappa n/(64\Lambda)\rfloor$, and
\[
 \mathrm{Bad}_n=\{X_t\le D_n\ \forall t<n\}\cap\{\Dg{X}{n-1}{0}\ge2\}.
\]
By Proposition~\ref{prop:towers}, on $\mathrm{Bad}_n$ some $T\in\cT(n,D)$ is attained by $X$. By
Proposition~\ref{prop:escape} the hypotheses of Lemma~\ref{lem:weighted} hold with $\rho=\rho_n$ and the
events $\Gl_i,\Gr_i$ of Section~\ref{sec:good}. Hence, by Lemma~\ref{lem:weighted},
Proposition~\ref{prop:count} and \eqref{eq:count},
\[
 \P(\mathrm{Bad}_n)\le\P(|\cJ_n|<2K)+2\,|\cT(n,D)|\,\rho_n^{K}
 \le94e^{-\kappa n/(130\Lambda)}+2\exp\bigl(5D_n\log(n+1)-c_0q_*(n)K\bigr).
\]
By (H4), $D_n\log n=o(nq_*(n))$, so the exponent is at most $-c_0\kappa\,nq_*(n)/(130\Lambda)$ for large
$n$, and by (H2) this is at most $-3\log n$ eventually. Thus $\sum_n\P(\mathrm{Bad}_n)<\infty$ and almost
surely only finitely many $\mathrm{Bad}_n$ occur. By (H4), almost surely $X_t\le D_n$ for all $t<n$ once
$n$ is large; therefore almost surely $\Dg{X}{n-1}{0}\le1$ for all large $n$.\qed

\section{Twin pairs near a positive proportion of units}\label{sec:twin}

Let $z\ge2$, $Q=\prod_{p\le z}p$ and $U=\{m\in\Z:\gcd(m,Q)=1\}$. For a finite set $\fh\subset\Z$ let
$\nu_p(\fh)$ be the number of residue classes modulo $p$ occupied by $\fh$. By the Chinese remainder
theorem,
\begin{equation}\label{eq:crt}
 N(\fh):=\#\{s\bmod Q:\ s+h\in U\ \forall h\in\fh\}=Q\prod_{p\le z}\Bigl(1-\frac{\nu_p(\fh)}p\Bigr).
\end{equation}
This count is exact; it is the only place where the arithmetic of the sieve enters. Put
\[
 \Pi=\prod_{7\le p\le z}\Bigl(1-\frac1p\Bigr),\qquad L=\lceil\Pi^{-2}\rceil,\qquad H=30L+2,\qquad
 \cH=\{30,60,\dots,30L\},
\]
with $\Pi=1$ if $z<7$.

\begin{proposition}\label{prop:twin}
There are absolute constants $\kappa_1\in(0,1]$ and $C_1\ge1$ such that, for every $z\ge2$, at least
$\kappa_1\varphi(Q)$ residues $s\bmod Q$ with $s\in U$ have the following three properties, where
$W_0=\lceil C_1/\Pi\rceil$:
\begin{enumerate}
\item[(i)] there is $t$ with $t,t+2\in U$, $s<t$ and $t+2\le s+H$;
\item[(ii)] there is $t'$ with $t',t'+2\in U$, $s-H\le t'$ and $t'+2<s$;
\item[(iii)] $\#(U\cap[s-H,s+H])\le W_0$.
\end{enumerate}
\end{proposition}

The proof occupies the rest of this section. For $m\ne0$ and $B\ge0$ let
$G_B(m)=\prod_{p\mid m,\ p\ge7}(1+B/p)$.

\begin{lemma}\label{lem:avg}
For every $B\ge0$ there is $C_B\ge1$ such that for all $L\ge1$, all integers $c$ with $|c|\le30L+2$ and
both signs,
\[
 \sum_{\substack{1\le u\le L\\ \pm30u+c\ne0}}G_B(\pm30u+c)\le C_BL .
\]
\end{lemma}

\begin{proof}
Let $\cD$ be the set of squarefree integers all of whose prime factors are at least $7$. Then
$G_B(m)=\sum_{d\mid m,\ d\in\cD}B^{\omega(d)}/d$. The values $m=\pm30u+c$ satisfy $0<|m|\le62L$, and for
$d\in\cD$ the congruence $\pm30u+c\equiv0\pmod d$ has at most $L/d+1$ solutions $u\le L$ because
$\gcd(d,30)=1$. Hence the sum is at most
\[
 \sum_{d\in\cD,\ d\le62L}\frac{B^{\omega(d)}}{d}\Bigl(\frac Ld+1\Bigr)
 \le L\prod_p\Bigl(1+\frac B{p^2}\Bigr)+\prod_{7\le p\le62L}\Bigl(1+\frac Bp\Bigr)
 \le L\prod_p\Bigl(1+\frac B{p^2}\Bigr)+(\log62L)^B,
\]
using $\sum_{7\le p\le x}1/p\le\log\log x$ for $x\ge7$, which follows from the explicit form of Mertens'
second theorem in \cite[\S3]{RS}. The last term is $O_B(L)$.
\end{proof}

\begin{proof}[Proof of Proposition~\ref{prop:twin}]
For $s\in U$ let
\[
 c_f(s)=\#\{h\in\cH:s+h,\ s+h+2\in U\},\qquad c_b(s)=\#\{h'\in\cH:s-h',\ s-h'+2\in U\},
\]
and $Y(s)=c_f(s)c_b(s)$ for $s\in U$, $Y(s)=0$ otherwise. If $Y(s)>0$ then (i) holds with $t=s+h$ and (ii)
holds with $t'=s-h'$, since $t'+2\le s-28$.

\emph{Patterns.} Every pattern in the two moment computations below consists of $0$, of points $h,h+2$ with $h\in\cH$ and of points
$-h',-h'+2$ with $h'\in\cH$. Modulo $2$, $3$ and $5$ it occupies exactly the classes of $0$ and $2$, so
$\nu_2=1$, $\nu_3=\nu_5=2$. Let $\varpi=\prod_{p\le\min(z,5)}(1-\nu_p/p)$; then
$\varpi\ge\frac38\prod_{p\le\min(z,5)}(1-1/p)$, so that
\begin{equation}\label{eq:phi}
 Q\,\varpi\,\Pi\ge\tfrac38\varphi(Q).
\end{equation}

\emph{First moment.} For $h,h'\in\cH$ the pattern $\{0,h,h+2,-h',-h'+2\}$ has $\nu_p\le5$ for $p\ge7$.
Since $(1-x)^5\le1-5x+10x^2$ on $[0,1]$, one checks that $1-5/p\ge(1-1/p)^5(1-25/p^2)$ for $p\ge7$. With
$c_5=\prod_{p\ge7}(1-25/p^2)>0$, \eqref{eq:crt} gives
\[
 M_1:=\sum_{s\bmod Q}Y(s)=\sum_{h,h'\in\cH}N(\{0,h,h+2,-h',-h'+2\})\ge c_5\,Q\varpi\,\Pi^5L^2 .
\]

\emph{Second moment.} We have
\[
 M_2:=\sum_{s\bmod Q}Y(s)^2=\sum_{h_1,h_2,h_1',h_2'\in\cH}N(\fh),\qquad
 \fh=\{0\}\cup\{h_i,h_i+2\}_{i=1,2}\cup\{-h'_i,-h'_i+2\}_{i=1,2}.
\]
Because all shifts are multiples of $30$, the points $h_1,h_1+2,h_2,h_2+2$ are distinct unless $h_1=h_2$,
likewise for the primed shifts, and points of the three groups never coincide. So $\fh$ has $k=9$ points
if $h_1\ne h_2$ and $h_1'\ne h_2'$, $k=7$ points if exactly one equality holds, and $k=5$ points if both
hold. Let $\Delta(\fh)=\prod_{a<b\in\fh}(b-a)\ne0$. For $7\le p\le z$: if $p\nmid\Delta$ then $\nu_p=k$ and
$1-k/p\le(1-1/p)^k$; if $p\mid\Delta$ then $1-\nu_p/p\le1=(1-1/p)^k(1-1/p)^{-k}$. Hence
\[
 N(\fh)\le Q\varpi\,\Pi^k\,F(\fh),\qquad F(\fh)=\prod_{p\mid\Delta(\fh),\ p\ge7}\Bigl(1-\frac1p\Bigr)^{-k}
 \le\prod_{a<b\in\fh}G_B(b-a),
\]
with $B=9(7/6)^{10}$, because $(1-1/p)^{-k}\le1+B/p$ for $p\ge7$ and $k\le9$. There are at most $36$ pairs
and each $G_B(b-a)\ge1$, so
$F(\fh)\le\max_{a<b}G_B(b-a)^{36}\le\sum_{a<b}G_{B'}(b-a)$ with $B'=7((1+B/7)^{36}-1)$, using
$(1+B/p)^{36}\le1+B'/p$ for $p\ge7$. (The product defining $F$ may be restricted to $p\le z$; the larger product is still an upper bound.)

Fix one of the four coincidence patterns ($h_1\ne h_2$ and $h_1'\ne h_2'$; $h_1=h_2$ only; $h_1'=h_2'$
only; both), with $f=4,3,3,2$ free shifts in $\cH$, and fix a pair $a<b$ of points of $\fh$. If
$b-a=\pm2$ then $G_{B'}(b-a)=1$, and the pair contributes at most $L^f$ to the sum of
$\sum_{a<b}G_{B'}(b-a)$ over the tuples of the pattern. Otherwise $b-a=\varepsilon v+\varepsilon'v'+c$
with $v\ne v'$ free shifts, $\varepsilon\in\{\pm1\}$, $\varepsilon'\in\{0,\pm1\}$ and $c\in\{0,\pm2\}$. This
integer is non-zero on the pattern: it is $\equiv\pm2\pmod{30}$ if $c\ne0$; if $c=0$ it is a shift, a sum
of two shifts, or a difference of two shifts that are distinct by the definition of the pattern. Fix all
free shifts other than $v$ and write $v=30u$; then $b-a=\pm30u+c'$ with $|c'|\le30L+2$, and by
Lemma~\ref{lem:avg} the sum of $G_{B'}(b-a)$ over the admissible $u\le L$ is at most $C_{B'}L$. Summing over
the other $f-1$ shifts gives at most $C_{B'}L^f$. As there are at most $36$ pairs, the sum of $F(\fh)$
over the tuples of the pattern is at most $36\,C_{B'}L^{f}$. Therefore, since $L\Pi^2\ge1$,
\[
 M_2\le36\,C_{B'}\,Q\varpi\,(\Pi^9L^4+2\Pi^7L^3+\Pi^5L^2)\le144\,C_{B'}\,Q\varpi\,\Pi^9L^4 .
\]

\emph{Conclusion.} By the Cauchy--Schwarz inequality and \eqref{eq:phi},
\[
 \#\{s\bmod Q:Y(s)>0\}\ge\frac{M_1^2}{M_2}\ge\frac{c_5^2}{144\,C_{B'}}\,Q\varpi\,\Pi\ge\kappa_0\,\varphi(Q),
 \qquad\kappa_0:=\frac{c_5^2}{384\,C_{B'}} .
\]

\emph{Window size.} Let $n_w(s)=\#(U\cap[s-H,s+H])$. By \eqref{eq:crt}, for $h\ne0$,
$N(\{0,h\})\le Q\prod_{p\le z}(1-\frac1p)^2\prod_{p\mid h}(1-\frac1p)^{-1}\le\varphi(Q)\frac{\varphi(Q)}{Q}\frac{|h|}{\varphi(|h|)}$,
and $\sum_{h\le H}h/\varphi(h)\le H\prod_p(1+\frac1{p(p-1)})\le2H$. Thus
\[
 \sum_{s\in U\bmod Q}n_w(s)=\sum_{|h|\le H}N(\{0,h\})\le\varphi(Q)\Bigl(1+4H\frac{\varphi(Q)}Q\Bigr)
 \le\varphi(Q)\,\frac{249}{\Pi},
\]
since $\varphi(Q)/Q\le\Pi$ and $H\Pi\le62/\Pi$. With $C_1=498/\kappa_0$, at most
$\frac{\kappa_0}2\varphi(Q)$ residues $s\in U$ have $n_w(s)>W_0$. The proposition follows with
$\kappa_1=\kappa_0/2$.
\end{proof}

\section{Proof of Theorem~\ref{thm:granville}}\label{sec:proof2}

Let $S$, $q$ be as in Theorem~\ref{thm:granville}, enumerate $S=\{s_1<s_2<\dots\}$ and put $q_j=q(s_j)$.
Write $\mu(y)=\sum_{m\in S,\ m\le y}q(m)$. All statements are for sufficiently large $n$ or $k$.

\subsection{Elementary facts}
\begin{itemize}
\item[(F1)] On $[e,\infty)$ the function $\lambda\mapsto\lambda e^{-\sqrt{\log\lambda}}$ is increasing with
derivative in $(0,1)$. Hence $A_k$ is increasing for $k\ge4$, $A_{k+1}-A_k\le\log2$, and $A_k\ge A_{13}>2$ for
$k\ge13$, while $A_k<2$ for $2\le k\le12$ ($A_{12}=1.9405$, $A_{13}=2.0457$). In particular $2\mid Q_k$ and $S$ consists of odd integers.
\item[(F2)] We have
$Q_k/\varphi(Q_k)=\prod_{p\le A_k}\frac p{p-1}\le\prod_{2\le m\le A_k}\frac m{m-1}\le A_k$. Hence, for
$m\in\mathfrak B_k$ and $k\ge13$, $q(m)\le A_k/\log2^k=e^{-\sqrt{\log(k\log2)}}<\frac14$. Also
$q(m)\ge1/\log m$. Moreover $Q_k/\varphi(Q_k)\le6\log A_k\le6\log k$, by the explicit form of Mertens' third theorem in
\cite[\S3]{RS}, $\prod_{p\le x}\frac p{p-1}<e^\gamma\log x\,(1+\log^{-2}x)$ for $x>1$.
\item[(F3)] $Q_k\le4^{A_k}\le2^{k/3}$ for $k\ge13$, since $\prod_{p\le x}p\le4^x$ and
$2\log2\cdot e^{-\sqrt{\log(13\log2)}}<\frac13$.
\item[(F4)] Any $Q_k$ consecutive integers contain exactly $\varphi(Q_k)$ integers coprime to $Q_k$. Hence
for an interval $(u,v]\subset\mathfrak B_k$,
\[
 \frac{v-u-Q_k}{\log2^{k+1}}\le\sum_{m\in S\cap(u,v]}q(m)\le\frac{v-u+Q_k}{\log2^k} .
\]
By (F3) a full block contributes $\frac{2^k}{k\log2}(1+O(1/k))$; these terms grow geometrically, so the
blocks below $2^k$ contribute $(1+o(1))\frac{2^k}{k\log 2}$ in total, and adding the partial block gives
$\mu(y)=(1+o(1))\,y/\log y$ as $y\to\infty$.
\end{itemize}

By (F4), if $\frac n4\le\mu(y)\le2n+1$ then $\frac n5\log n\le y\le3n\log n$ for large $n$. For $j\in J_n$ we
have $\mu(s_j)=\mu_j+q_j\in[\frac n4,2n+\frac14]$. So the integers $s_j$,
$j\in J_n$, lie in an interval $[y_a,y_b]$ with $y_b/y_a\le15$, which meets at most five consecutive
blocks $\mathfrak B_k$, $k_a\le k\le k_a+4$, each with $\frac n{10}\log n\le2^k\le3n\log n$.

\subsection{Hypotheses (H1), (H2), (H4)}
\emph{(H1).} For $m\in\mathfrak B_k$ and $m'\in\mathfrak B_{k'}$ with $k_a\le k'\le k\le k_a+4$, the ratio
$\frac{Q_k/\varphi(Q_k)}{Q_{k'}/\varphi(Q_{k'})}$ is the product of $p/(p-1)$ over the primes in
$(A_{k'},A_k]$, an interval of length less than $3$ contained in $(2,\infty)$; it contains at most two
primes, so the ratio is at most $\frac94$. The ratio of the logarithms is at most $\frac{18}{13}$. Hence
$q^*(n)\le4q_*(n)$.

\emph{(H2).} $q_*(n)\ge1/\log(3n\log n)\ge1/(2\log n)$.

\emph{(H4).} Let $D=D_n=\lceil\sqrt n\,\rceil$; then $D_n\log n=o(n/\log n)=o(nq_*(n))$. Let $y_c$ be the
least integer with $\mu(y_c)\ge2n$, so $y_c\le3n\log n$. By \eqref{eq:chernoff},
$\P(g_n>y_c)=\P(\#(\cG\cap[1,y_c])\le n)\le e^{-n/4}$. If $X_t>D$ for some $t<n$ and $g_n\le y_c$, then
$u=g_t\le y_c$ satisfies $\cG\cap(u,u+2D+2]=\emptyset$. For a fixed integer $u\le y_c$ with
$u>2^{k_0}$, the interval $(u,u+2D+2]$ contains a subinterval of length at least $D/2$ lying in a single
block $\mathfrak B_k$ with $k\ge k_0$ and $2^k\le2y_c$. Indeed, let $\mathfrak B_{k^*}$ be the block
containing $u+2D+2$. If $u+D+1\ge2^{k^*}$, take $(u+D+1,u+2D+2]\subset\mathfrak B_{k^*}$. Otherwise
$(u,2^{k^*}]$ has length greater than $D+1$ and $k^*>k_0$; if $u\ge2^{k^*-1}$ take $(u,2^{k^*}]$, and if
not, take $\mathfrak B_{k^*-1}$ itself, whose length $2^{k^*-1}$ is at least half of $2^{k^*}-u$. By (F3), $Q_k\le(6n\log n)^{1/3}\le D/4$, so by (F4) the sum of
$q(m)$ over this subinterval is at least $\frac{D/4}{\log(4y_c)}\ge\frac{\sqrt n}{8\log n}$. Therefore
\[
 \P(\exists t<n:X_t>D_n)\le e^{-n/4}+3n\log n\cdot e^{-\sqrt n/(8\log n)},
\]
which is summable, and by the Borel--Cantelli lemma almost surely $\max_{t<n}X_t\le D_n$ for all large $n$.

\subsection{Hypothesis (H3)}
Let $\kappa_1,C_1$ be the constants of Proposition~\ref{prop:twin} and $\kappa=\kappa_1/4$, $\Lambda=4$. For
$k\ge13$ apply Proposition~\ref{prop:twin} with $z=A_k$, and write $H_k$, $W_{0,k}$, $\Pi_k$ for the
resulting quantities. Since $\Pi_k\ge\varphi(Q_k)/Q_k$, (F2) gives $W_{0,k}\le6C_1\log k+1$ and
$H_k\le30(36\log^2k+1)+2$.

\emph{Transfer to $S$.} Let $s=s_j\in S\cap\mathfrak B_k$ with $[s-H_k,s+H_k]\subset\mathfrak B_k$. On this
window $S$ coincides with the set of integers coprime to $Q_k$. If $s$ has properties (i)--(iii) of
Proposition~\ref{prop:twin}, then: the twin $t=s_a$, $t+2=s_{a+1}$ of (i) has $j<a$ and, since the indices
$j+1,\dots,a+1$ are elements of $S\cap(s,s+H_k]$, $a+1\le j+W_{0,k}$; the twin $t'=s_b$,
$t'+2=s_{b+1}$ of (ii) has $b+1<j$ and $j-b\le W_{0,k}$. So $j$ is $W_{0,k}$-good.

\emph{Monotonicity.} For $j\in J_n$ with $s_j\in\mathfrak B_k$ we have, by (F2),
$W_n\ge1/q_*(n)\ge1/q(s_j)\ge\frac{k\log2}{6\log k}\ge6C_1\log k+1\ge W_{0,k}$ for large $k$. Hence a
$W_{0,k}$-good index is $W_n$-good.

\emph{Density.} Let $I=[s_{j_1},s_{j_2})$, where $j_i=j_i(n)$; it contains exactly $j_2-j_1$ elements of
$S$ and meets at most five blocks. For each such block let
$I_k=I\cap(2^k+H_k,2^{k+1}-H_k]$, an interval of integers of length $\ell_k$. By periodicity and
Proposition~\ref{prop:twin}, at least $\lfloor\ell_k/Q_k\rfloor\kappa_1\varphi(Q_k)$ elements of
$S\cap I_k$ have properties (i)--(iii), while $\#(S\cap I_k)\le(\ell_k/Q_k+1)\varphi(Q_k)$. If
$\ell_k\ge2Q_k$ then $\lfloor\ell_k/Q_k\rfloor\ge\frac13(\ell_k/Q_k+1)$, so at least
$\frac{\kappa_1}3\#(S\cap I_k)$ indices $j$ with $s_j\in I_k$ are $W_n$-good. The elements of $S\cap I$ not
covered by an $I_k$ with $\ell_k\ge2Q_k$ number at most $5(2H_k+2+3Q_k)\le n^{1/2}$ in total by (F3). On
the other hand $j_2-j_1\ge(\mu_{j_2}-\mu_{j_1})/q^*(n)\ge n/2$. Therefore at least
$\frac{\kappa_1}3(j_2-j_1-n^{1/2})\ge\kappa(j_2-j_1)$ indices in $[j_1,j_2)$ are $W_n$-good, which is (H3).

\subsection{Conclusion}
The standing assumptions of Section~1.2 hold by (F1) and (F2), and $\sum_jq_j=\infty$ by (F4). So
Theorem~\ref{thm:abstract} applies and proves Theorem~\ref{thm:granville}.\qed

\section{The admissible window}\label{sec:window}

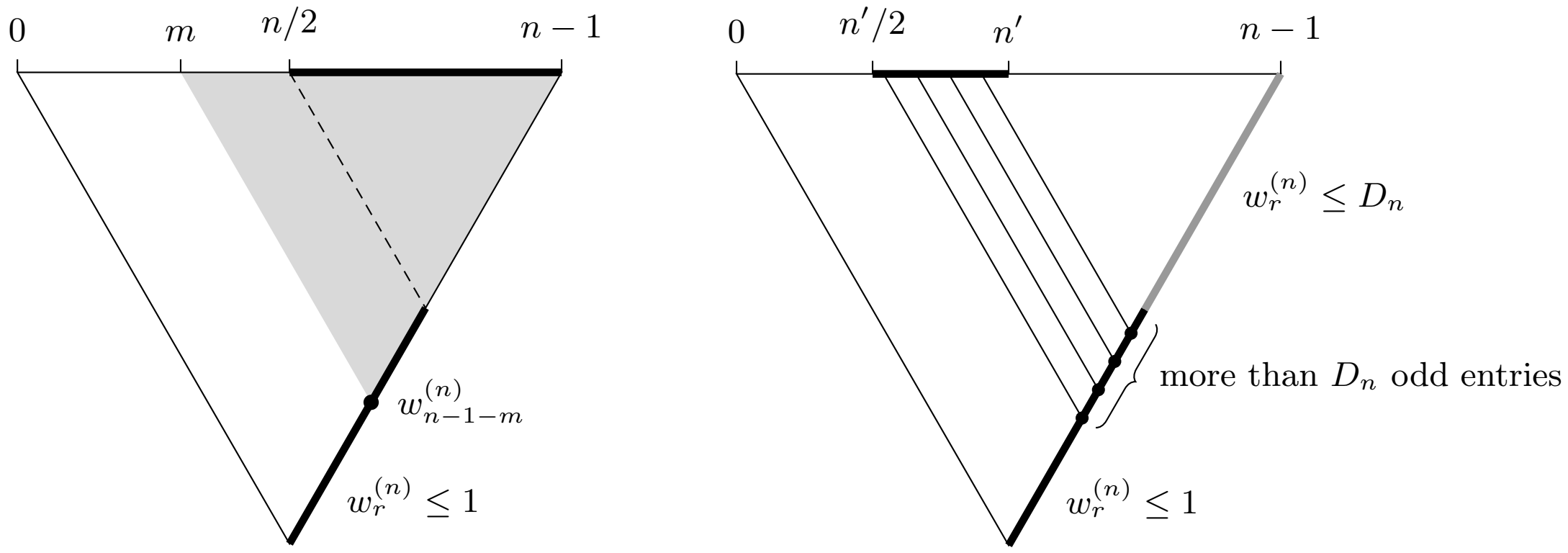
\begin{figure}[t]
\centering
\begin{tikzpicture}[font=\footnotesize,baseline=(current bounding box.north)]
 \fill[black!15] (1.5,0) -- (5,0) -- (3.25,-3.031) -- cycle;
 \draw[densely dashed] (2.5,0) -- (3.75,-2.165);
 \draw (0,0) -- (5,0) -- (2.5,-4.33) -- cycle;
 \draw[line width=2pt] (2.5,0) -- (5,0);
 \draw[line width=2pt] (3.75,-2.165) -- (2.5,-4.33);
 \fill (3.25,-3.031) circle (2pt);
 \foreach \x/\l in {0/0,1.5/m,2.5/{n/2},5/{n-1}}{\draw (\x,0) -- (\x,0.12); \node[above=1pt] at (\x,0.12) {$\l$};}
 \node[right=3pt] at (3.25,-3.031) {$\wn_{n-1-m}$};
 \node[right=4pt] at (2.75,-3.9) {$\wn_r\le1$};
\end{tikzpicture}
\qquad
\begin{tikzpicture}[font=\footnotesize,baseline=(current bounding box.north)]
 \draw (0,0) -- (5,0) -- (2.5,-4.33) -- cycle;
 \draw[line width=2pt,black!40] (5,0) -- (3.75,-2.165);
 \draw[line width=2pt] (3.75,-2.165) -- (2.5,-4.33);
 \foreach \a/\c/\d in {1.35/3.175/-3.161,1.65/3.325/-2.901,1.95/3.475/-2.641,2.25/3.625/-2.382}{
   \draw (\a,0) -- (\c,\d); \fill (\c,\d) circle (1.7pt);}
 \draw[line width=2pt] (1.25,0) -- (2.5,0);
 \foreach \x/\l in {0/0,1.25/{n'/2},2.5/{n'},5/{n-1}}{\draw (\x,0) -- (\x,0.12); \node[above=1pt] at (\x,0.12) {$\l$};}
 \node[right=4pt] at (4.375,-1.083) {$\wn_r\le D_n$};
 \draw[decorate,decoration={brace,amplitude=3pt}] (3.85,-2.3) -- (3.3,-3.25)
   node[midway,right=5pt] {more than $D_n$ odd entries};
 \node[right=4pt] at (2.75,-3.9) {$\wn_r\le1$};
\end{tikzpicture}
\caption{The proof of Theorem~\ref{thm:complete}(i). The right edge of the triangle is the antidiagonal
$\wn$, with $r$ increasing downwards. Left (Lemma~\ref{lem:deep}): for $m\le n/2$ the entry
$\wn_{n-1-m}$ is the bottom vertex of the triangle with top row $X_m,\dots,X_{n-1}$ (shaded; the dashed
line is its left side for $m=n/2$). This top row contains the window $[n/2,n)$ of the good indices
(heavy), so the tower argument applies in each of these triangles and bounds the lower half of $\wn$ by
$1$. Right (Lemma~\ref{lem:odd} at the scale $n'=\lfloor n/2\rfloor$): for $m\in[n'/2,n')$ the left
diagonal of $X_m$ ends at $\wn_{n-1-m}$, which is a fold of $X_m$ with creases read from the later terms,
and whose parity is that of $X_m$ plus a function of those terms. This gives more than $D_n$ odd
entries in the lower half, which is what \eqref{eq:complete} needs for the entries of the upper half
(grey), bounded by $D_n$.}\label{fig:halves}
\end{figure}

We return to the random set $\cG$ of Section~1.2 and use the notation of Section~\ref{sec:folding}. For
$n\ge1$ let
\[
 \wn=\bigl(\Dg{X}{r}{n-1-r}\bigr)_{0\le r<n},\qquad \sigma_n=|\wn|,\qquad \cA_n=\cA_{\wn}
 =\{v\in\N:F_{\wn}(v)\le1\}.
\]
Here $\wn$ is the right antidiagonal issued from $X_{n-1}$; it is a function of $g_0,\dots,g_n$. By
Lemma~\ref{lem:corner}, $\Dg{X}{n}{0}=F_{\wn}(X_n)$. So $\cA_n$ is the set of values of the next gap
$X_n$ for which the new entry of the left diagonal is $0$ or $1$; we call it the \emph{admissible
window}. The conclusion of Theorem~\ref{thm:abstract} is that $X_n\in\cA_n$ for all large $n$. By
Lemma~\ref{lem:fold}(c) and Proposition~\ref{prop:complete},
\begin{equation}\label{eq:window}
 \max\cA_n=\sigma_n+1,\qquad \Dg{X}{n}{0}\ge X_n-\sigma_n,\qquad
 \cA_n=[0,\sigma_n+1]\iff\wn\text{ is complete}.
\end{equation}
So Theorem~\ref{thm:complete}(ii) follows from (i), and (i) says that $\wn$ is complete. The proof of
(i) treats the two halves of the antidiagonal differently (Figure~\ref{fig:halves}). The entries of the lower half,
$r\ge n/2-1$, are bottom vertices of triangles whose top rows contain all the indices in $[n/2,n)$, and
the argument of Section~\ref{sec:proof1} shows that they are at most $1$; for them \eqref{eq:complete} is
trivial. The entries of the upper half are at most $D_n$, and for them it is enough that the lower
half contains at least $D_n$ odd entries. Odd entries are produced by the escape of
Section~\ref{sec:good}, used at the scale $n/2$.

\begin{lemma}[Odd entries]\label{lem:odd}
Assume \textup{(H1)} and \textup{(H3)}, and let $c_0$ be the constant of Section~\ref{sec:good}. For all
sufficiently large $n$ and every $N\ge n$,
\begin{multline*}
 \P\Bigl(\#\bigl\{m:\tfrac n2\le m<n,\ \Dg{X}{N-1-m}{m}\text{ is odd}\bigr\}\le\frac{c_0\kappa}{64\Lambda}\,nq_*(n)\Bigr)\\
 \le\exp\Bigl(-\frac{c_0\kappa}{256\Lambda}\,nq_*(n)\Bigr)+94\,e^{-\kappa n/(130\Lambda)} .
\end{multline*}
\end{lemma}

The entries counted here are the entries $w^{(N)}_r$ of the antidiagonal $w^{(N)}$ with $r=N-1-m$, that
is, with $N-n\le r\le N-1-n/2$.

\begin{proof}
Let $n$ be large and let $\Gl_m$, $\rho=\rho_n$ and $\cJ_n$ be as in Section~\ref{sec:good}; put
$p=1-\rho=c_0q_*(n)$. Fix $N\ge n$, and for $n/2\le m<n$ let $Y_m=\one[\Dg{X}{N-1-m}{m}\text{ is odd}]$. By
Lemma~\ref{lem:corner}, $\Dg{X}{N-1-m}{m}=F_{w'}(X_m)$ with $w'$ a function of
$X_{m+1},\dots,X_{N-1}$, and by Lemma~\ref{lem:fold}(b), $Y_m=0$ if and only if $X_m$ belongs to
$A_m=\{v\in\N:v\equiv|w'|\pmod2\}$. This is a $2$-separated random set measurable with respect to
$\Fl_m$. By Proposition~\ref{prop:escape} and \eqref{eq:escL},
\[
 \P(Y_m=1\mid\Fl_m)\ge p\qquad\text{a.s. on }\Gl_m .
\]
Let $\beta=1-p\,(1-e^{-1})$ and, for $n/2\le m\le n$,
\[
 U_m=\prod_{m\le m'<n}\exp\bigl(-Y_{m'}\one[\Gl_{m'}]\bigr)\,\beta^{-\one[\Gl_{m'}]} ,
\]
so that $U_n=1$. As in the proof of Lemma~\ref{lem:weighted}, $U_{m+1}$ is $\Fl_m$-measurable, since
$Y_{m'}$ is a function of $X_{m'},\dots,X_{N-1}$ and $\Gl_{m'}\in\Fl_{m'}\subset\Fl_m$ for $m'>m$. On
$\Gl_m$ we have $\E[e^{-Y_m}\mid\Fl_m]=1-(1-e^{-1})\,\P(Y_m=1\mid\Fl_m)\le\beta$, so
$\E[U_m\mid\Fl_m]\le U_{m+1}$ in all cases, and $\E U_{\lceil n/2\rceil}\le1$. Let
$O=\sum_m Y_m\one[\Gl_m]$ and let $G$ be the number of $m$ for which $\Gl_m$ occurs; then
$G\ge|\cJ_n|$. For an integer $K\ge0$, on the event $\{G\ge K,\ O\le pK/2\}$,
\[
 U_{\lceil n/2\rceil}=e^{-O}\beta^{-G}\ge\exp\bigl(-\tfrac12pK+(1-e^{-1})pK\bigr)\ge e^{pK/8},
\]
because $\beta\le\exp(-p(1-e^{-1}))$ and $1-e^{-1}-\frac12>\frac18$. By Markov's inequality,
$\P(|\cJ_n|\ge K,\ O\le pK/2)\le e^{-pK/8}$. Take $K=\lceil\kappa n/(32\Lambda)\rceil$. By
Proposition~\ref{prop:count}, $\P(|\cJ_n|<K)\le94e^{-\kappa n/(130\Lambda)}$. The number of odd entries in
the statement is at least $O$, and $pK/2\ge c_0\kappa\,nq_*(n)/(64\Lambda)$, $pK/8\ge c_0\kappa\,nq_*(n)/(256\Lambda)$.
\end{proof}

\begin{lemma}[Deep entries]\label{lem:deep}
Assume \textup{(H1)--(H4)}. Almost surely, for all sufficiently large $n$ and all integers $m$ with
$0\le m\le n/2$, we have $\Dg{X}{n-1-m}{m}\le1$. That is, $\wn_r\le1$ whenever $r\ge n/2-1$.
\end{lemma}

\begin{proof}
Let $n$ be large, $D=D_n$ and $K=\lfloor\kappa n/(64\Lambda)\rfloor$ as in Section~\ref{sec:proof1}. For
an integer $m\in[0,n/2]$ let $L=n-m$ and let $X'=(X_{m+t})_{t\ge0}$, so that
$\Dg{X'}{L-1}{0}=\Dg{X}{n-1-m}{m}$, and put
\[
 \mathrm{Bad}_{n,m}=\{X_t\le D_n\ \forall t<n\}\cap\{\Dg{X}{n-1-m}{m}\ge2\}.
\]
By Proposition~\ref{prop:towers}, applied with $L$ in place of $n$, on $\mathrm{Bad}_{n,m}$ some
$T\in\cT(L,D)$ is attained by $X'$. We apply Lemma~\ref{lem:weighted} to the variables
$X'_0,\dots,X'_{L-1}$ with the $\sigma$-algebras $\Fl_{m+t}$, $\Fr_{m+t}$, the events $\Gl_{m+t}$,
$\Gr_{m+t}$ of Section~\ref{sec:good} ($0\le t<L$) and $\rho=\rho_n$. Its hypotheses hold: $X'_s=X_{m+s}$
is $\Fl_{m+t}$-measurable for $s>t$ and $\Fr_{m+t}$-measurable for $s<t$, and \eqref{eq:escL},
\eqref{eq:escR} hold at every index $m+t<n$ by Proposition~\ref{prop:escape}. The set of indices $t<L$ at
which both events occur is $\cJ_n-m$, because $\cJ_n\subset[n/2,n)\subset[m,n)$. Hence
\[
 \P\bigl(T\text{ is attained by }X',\ |\cJ_n|\ge2K\bigr)\le2\rho_n^K\qquad(T\in\cT(L,D)).
\]
By \eqref{eq:count}, $|\cT(L,D)|\le2^D\binom{L+D}{D}^2\le2^D\binom{n+D}{D}^2\le\exp(5D_n\log(n+1))$, as in
Section~\ref{sec:proof1}. There are at most $n/2+1$ values of $m$, so
\[
 \P\Bigl(\bigcup_{0\le m\le n/2}\mathrm{Bad}_{n,m}\Bigr)\le\P(|\cJ_n|<2K)+(n+2)\exp\bigl(5D_n\log(n+1)-c_0q_*(n)K\bigr).
\]
By Proposition~\ref{prop:count} the first term is at most $94e^{-\kappa n/(130\Lambda)}$. By (H4) and (H2)
the exponent in the second term is at most $-c_0\kappa\,nq_*(n)/(130\Lambda)\le-4\log n$ for large $n$. So
these probabilities are summable, and almost surely only finitely many of the events
$\bigcup_m\mathrm{Bad}_{n,m}$ occur. By (H4), almost surely $X_t\le D_n$ for all $t<n$ once $n$ is large.
Finally $r=n-1-m$ runs over the integers in $[n/2-1,\,n-1]$ as $m$ runs over the integers in $[0,n/2]$.
\end{proof}

\begin{proof}[Proof of Theorem~\ref{thm:complete}]
Let $c=c_0\kappa/(64\Lambda)$; by the definitions in Section~\ref{sec:good}, $c_0$ depends only on
$\Lambda$ and $\kappa$.

\emph{(iii).} Apply Lemma~\ref{lem:odd} with $N=n$. By (H2) the right-hand side is at most $n^{-2}$ for
large $n$, so by the Borel--Cantelli lemma almost surely, for all large $n$, more than $c\,nq_*(n)$ of the
entries of $\wn$ are odd, and $\sigma_n\ge c\,nq_*(n)$.

\emph{(i).} Write $n'=\lfloor n/2\rfloor$ and apply Lemma~\ref{lem:odd} with $n'$ in place of $n$ and
$N=n$. Each value of $n'$ arises from two values of $n$, so the probabilities are again summable, and
almost surely, for all large $n$,
\begin{equation}\label{eq:lowerhalf}
 \#\{r:\ n-n'\le r<n,\ \wn_r\text{ odd}\}>c\,n'q_*(n').
\end{equation}
We compare the scales $n'$ and $n$. Since $\mu_{j+1}-\mu_j=q_j\le\frac12$ and $\mu_j\to\infty$, there is
$j$ with $\frac n4\le\mu_j\le\frac n4+\frac12\le2n'$, and such a $j$ lies in $J_n\cap J_{n'}$. By (H1) at the
scale $n'$, $q_*(n)\le q_j\le q^*(n')\le\Lambda q_*(n')$. Hence, by (H4), for large $n$,
\[
 c\,n'q_*(n')\ \ge\ \frac{c}{3\Lambda}\,nq_*(n)\ \ge\ D_n .
\]
Now let $n$ be so large that \eqref{eq:lowerhalf} and the conclusion of Lemma~\ref{lem:deep} hold and
$X_t\le D_n$ for all $t<n$, and let $r<n$. If $r\ge n/2-1$ then $\wn_r\le1$ by Lemma~\ref{lem:deep}, and
\eqref{eq:complete} holds at $r$. If $r<n/2-1$, then $r<n-n'$, so by \eqref{eq:lowerhalf}
$\sum_{i>r}\wn_i\ge D_n$, while $\wn_r\le\max_{t<n}X_t\le D_n$, because $|x-y|\le\max(x,y)$ for
$x,y\ge0$; again \eqref{eq:complete} holds at $r$. So $\wn$ is complete.

\emph{(ii)} follows from (i), Lemma~\ref{lem:corner} and \eqref{eq:window}.

\emph{Granville's model.} In the setting of Theorem~\ref{thm:granville}, (H1)--(H4) hold with
$\Lambda=4$ and an absolute $\kappa$, and $q_*(n)\ge1/(2\log n)$, by Section~\ref{sec:proof2}.
\end{proof}

The two halves use different parts of (H4). The upper half needs only $D_n\le c\,nq_*(n)/(3\Lambda)$; the
factor $\log n$ in (H4) is used by the count of towers in Lemma~\ref{lem:deep}, as in the proof of
Theorem~\ref{thm:abstract}. The bound (iii) loses a factor of order $\log n$ against the computations
of Remark~\ref{rem:bc}, which suggest $\sigma_n\sim n/2$: the escape probability $c_0q_*$ only uses one
pair of positions of the folded point.

\begin{remark}[Growth hypotheses]\label{rem:growth}
By \eqref{eq:window}, a gap $X_n\ge\sigma_n+2$ always produces an entry $\Dg{X}{n}{0}\ge2$, so every
theorem of this kind needs an upper bound for the gaps in terms of $\sigma_n$; a larger gap is not
folded at all, only translated.

(a) For independent terms this was made precise in \cite[Theorem~6.4]{No}, which addresses the gap
left open in \cite[Remark~4.5]{CHT}: there are independent $a_n$, each uniform on two consecutive
integers, with $a_n<n/2$ for $n\ge3$, for which the left diagonal is unbounded almost surely. So the hypothesis
$a_n\le\delta n$ of \cite[Theorem~1.3]{CHT} cannot be relaxed to $\delta=\frac12$. The mechanism is
\eqref{eq:window}: the terms are fair bits except at a sparse set of indices, for fair bits the entries
of the antidiagonal are independent fair bits, and $\sigma_n\approx n/2$.

(b) Conversely this mechanism stops at $\frac12$. Let $a_0,a_1,\dots$ be independent with
$\P(a_n\text{ odd})=\frac12$ for all $n$ (hypothesis (ii) of \cite[Theorem~1.3]{CHT} with
$\varepsilon=\frac12$ forces this for all but finitely many $n$), and define $\wn$, $\sigma_n$ as above with $a$ in
place of $X$. By the parity formula \cite[Lemma~3.10]{CHT}, the parity of $\wn_r$ is that of
$a_{n-1-r}$ plus a function of $a_{n-r},\dots,a_{n-1}$, so the parities of $\wn_0,\dots,\wn_{n-1}$ are
independent fair bits (compare \cite[Lemma~6.2]{No}). Hence $\sigma_n$ dominates a binomial variable with
parameters $n$ and $\frac12$, and if $a_n\le(\frac12-\eta)n$ then
$\P(a_n\ge\sigma_n+2)\le e^{-2\eta^2n}$ by Hoeffding's inequality. So under $a_n\le(\frac12-\eta)n$,
almost surely $a_n\le\sigma_n+1$ for all large $n$, and every later entry $\ge2$ of the left diagonal is
a \emph{hole} of an incomplete antidiagonal, that is, a point of $[0,\sigma_n+1]$ outside $\cA_{\wn}$
(Proposition~\ref{prop:complete}). We do not know whether such holes can recur for some law with
$\delta<\frac12$, that is, whether $\frac12$ is the exact constant in \cite[Theorem~1.3]{CHT} for
$\varepsilon=\frac12$. In simulations of six families of laws with spikes of height
$\theta n$ on a background of fair bits we saw no entry $\ge2$ beyond $n=1024$ for $\theta\le0.45$
(300 trials, $n\le2047$).

(c) In Theorems~\ref{thm:abstract} and~\ref{thm:complete} the corresponding question is whether (H4)
can be weakened to $D_n\le c\,nq_*(n)$ with the constant $c$ of Theorem~\ref{thm:complete}(iii), or to
$D_n\le c''n$. The proof of (iii) uses only (H1)--(H3), so with \eqref{eq:window} a gap
$X_n\le c\,nq_*(n)$ is eventually never beyond the window; what is missing for such gaps is the bound of
Lemma~\ref{lem:deep}.
\end{remark}

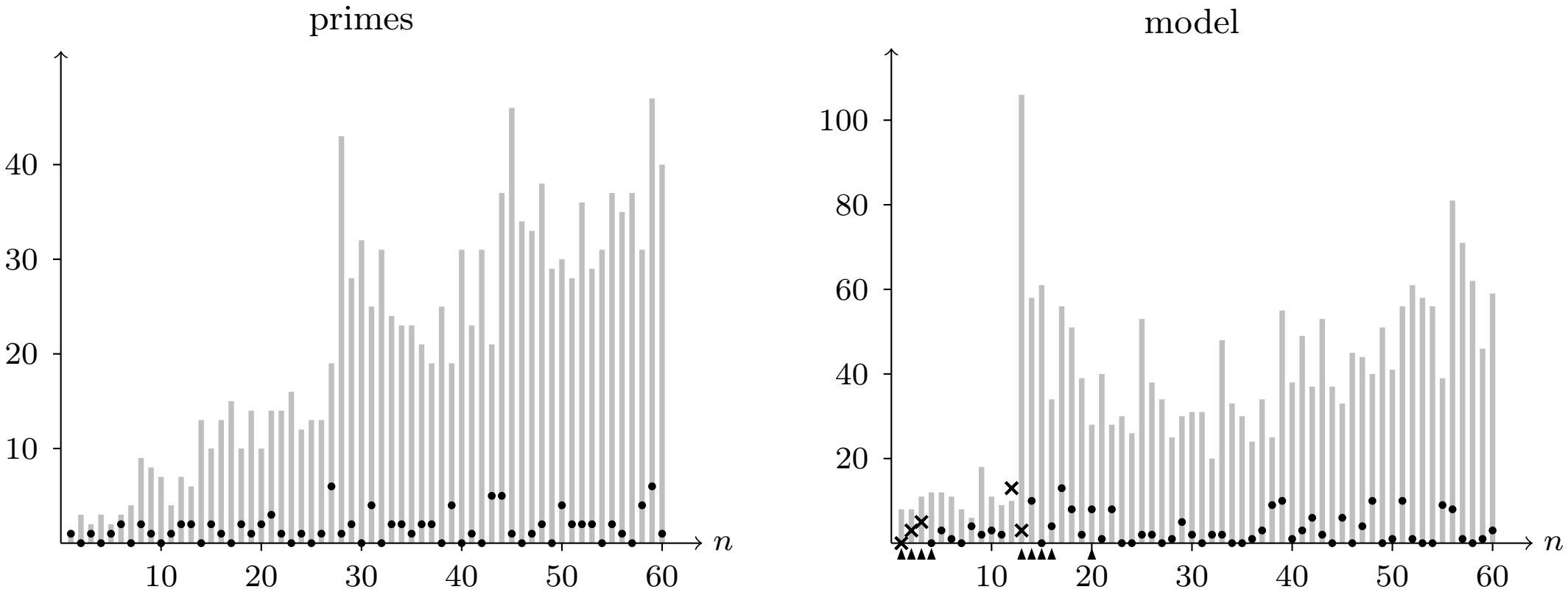
\begin{figure}[t]
\centering
\begin{tikzpicture}[x=0.09cm,y=0.085cm,font=\scriptsize]
 \foreach \n/\s in {%
   1/1,2/3,3/2,4/3,5/2,6/3,7/4,8/9,9/8,10/7,11/4,12/7,13/6,14/13,15/10,16/13,17/15,18/10,19/14,
   20/10,21/14,22/14,23/16,24/12,25/13,26/13,27/19,28/43,29/28,30/32,31/25,32/31,33/24,34/23,35/23,
   36/21,37/19,38/25,39/19,40/31,41/23,42/31,43/21,44/37,45/46,46/34,47/33,48/38,49/29,50/30,51/28,
   52/36,53/29,54/31,55/37,56/35,57/37,58/31,59/47,60/40}{\draw[black!25,line width=1.4pt] (\n,0) -- (\n,\s);}
 \draw[->] (0,0) -- (64,0) node[right=-1pt] {$n$};
 \draw[->] (0,0) -- (0,52);
 \foreach \x in {10,20,30,40,50,60}{\draw (\x,0) -- ++(0,-2pt) node[below] {\x};}
 \foreach \y in {10,20,30,40}{\draw (0,\y) -- ++(-2pt,0) node[left] {\y};}
 \draw plot[only marks,mark=*,mark size=0.8pt] coordinates {%
   (1,1) (2,0) (3,1) (4,0) (5,1) (6,2) (7,0) (8,2) (9,1) (10,0) (11,1) (12,2) (13,2) (14,0) (15,2)
   (16,1) (17,0) (18,2) (19,1) (20,2) (21,3) (22,1) (23,0) (24,1) (25,0) (26,1) (27,6) (28,1)
   (29,2) (30,0) (31,4) (32,0) (33,2) (34,2) (35,1) (36,2) (37,2) (38,0) (39,4) (40,0) (41,1)
   (42,0) (43,5) (44,5) (45,1) (46,0) (47,1) (48,2) (49,0) (50,4) (51,2) (52,2) (53,2) (54,0)
   (55,2) (56,1) (57,0) (58,4) (59,6) (60,1)};
 \node[above] at (30,52) {\footnotesize primes};
\end{tikzpicture}
\quad
\begin{tikzpicture}[x=0.09cm,y=0.038cm,font=\scriptsize]
 \foreach \n/\s in {%
   1/8,2/8,3/11,4/12,5/12,6/11,7/8,8/6,9/18,10/11,11/9,12/10,13/106,14/58,15/61,16/34,17/56,18/51,
   19/39,20/28,21/40,22/28,23/30,24/26,25/53,26/38,27/34,28/25,29/30,30/31,31/31,32/20,33/48,34/33,
   35/30,36/24,37/34,38/25,39/55,40/38,41/49,42/37,43/53,44/37,45/33,46/45,47/44,48/40,49/51,50/41,
   51/56,52/61,53/58,54/56,55/39,56/81,57/71,58/62,59/46,60/59}{\draw[black!25,line width=1.4pt] (\n,0) -- (\n,\s);}
 \draw[->] (0,0) -- (64,0) node[right=-1pt] {$n$};
 \draw[->] (0,0) -- (0,117);
 \foreach \x in {10,20,30,40,50,60}{\draw (\x,0) -- ++(0,-2pt) node[below] {\x};}
 \foreach \y in {20,40,60,80,100}{\draw (0,\y) -- ++(-2pt,0) node[left] {\y};}
 \draw plot[only marks,mark=*,mark size=0.8pt] coordinates {%
   (4,0) (5,3) (6,1) (7,0) (8,4) (9,2) (10,3) (11,2) (14,10) (15,0) (16,4) (17,13) (18,8) (19,2)
   (20,8) (21,1) (22,8) (23,0) (24,0) (25,2) (26,2) (27,0) (28,1) (29,5) (30,2) (31,0) (32,2)
   (33,2) (34,0) (35,0) (36,1) (37,3) (38,9) (39,10) (40,1) (41,3) (42,6) (43,2) (44,0) (45,6)
   (46,0) (47,4) (48,10) (49,0) (50,1) (51,10) (52,1) (53,0) (54,0) (55,9) (56,8) (57,1) (58,0)
   (59,1) (60,3)};
 \draw[thick] plot[only marks,mark=x,mark size=2.2pt] coordinates {(1,0) (2,3) (3,5) (12,13) (13,3)};
 \foreach \n in {1,2,3,4,13,14,15,16,20}{\fill (\n,0) ++(0,-1.2pt) -- ++(-1.1pt,-3pt) -- ++(2.2pt,0) -- cycle;}
 \node[above] at (30,117) {\footnotesize model};
\end{tikzpicture}
\caption{The window against the next term, for $1\le n\le60$. The grey bar at $n$ is the interval
$[0,\sigma_n+1]$ and the point on it is the next term. Left: the primes, with
$a_j=(p_{j+3}-p_{j+2})/2-1$; every antidiagonal is complete, so each bar is the admissible window. Right:
one sample of the set of Theorem~\ref{thm:granville} with $k_0=13$ (the elements from $8193$ to $8725$).
There $\wn$ is incomplete for the nine values of $n$ marked by triangles below the axis, the last being
$n=20$, and the next gap is outside the admissible window at the five crosses, $n=1,2,3,12,13$: beyond
the end of the bar for $n=12$, in a hole for the others. Nothing further of either kind occurs in this
sample up to $n=6000$. The vertical scales differ.}\label{fig:window}
\end{figure}

\begin{remark}[Complete antidiagonals: computations]\label{rem:bc}
(a) \emph{Primes.} Let $a_j=(p_{j+3}-p_{j+2})/2-1$ as in Section~1.1. For every $n$ with
$1\le n\le50{,}847{,}532$, that is, for the odd primes up to $10^9$, the antidiagonal $\wn$ is complete.
(The program checks \eqref{eq:complete} with $\wn_0$ replaced by $\wn_0+1$, which is stronger. It keeps
the first $1024$ rows of the array; no entry of row $1024$ exceeds $1$, which makes the truncated check
rigorous.) By \eqref{eq:window}, for each such $n$ the odd integers $q>p_{n+2}$ which, put in place of
the next prime, give a new entry $\Dg{a}{n}{0}\in\{0,1\}$ are exactly those with $q\le p_{n+2}+2\sigma_n+4$, with no
exception below that bound. Here $\sigma_n/n$ lies between $0.48$ and $0.51$ at seven sampled values of
$n$ between $2458$ and $27994$. That the admissible next terms of the primes form an interval of length about $n$
is conjectured in \cite[Conjecture~5.1]{VG}; Muney's criterion reduces it to a condition on one
antidiagonal, which is what was checked.

(b) \emph{The model.} For eight samples of the set $\cG$ of Theorem~\ref{thm:granville} with $k_0=13$,
each with $2\cdot10^6$ gaps (elements up to $3.2\cdot10^7$), the antidiagonal $\wn$ is incomplete for
between $3$ and $18$ values of $n$, all with $n\le20$, and complete for $20<n\le2\cdot10^6$ (rows
$0$ to $4095$ kept, no entry of row $4096$ exceeding $1$); the last entry $\ge2$ of the left diagonal also
occurs at some $n\le20$. At $n=60000$ the ratio $\sigma_n/n$ lies
between $0.499$ and $0.504$ in the eight samples, and the proportion of odd entries of $\wn$ between
$0.497$ and $0.504$.

(c) Figure~\ref{fig:window} shows $\sigma_n+1$ and the next term for $n\le60$, for the primes and for
one further sample of the model. At this size $\sigma_n/n$ is still above the values in (a) and (b):
at $n=60$ it is $0.65$ for the primes and $0.97$ in the sample, and at $n=6000$ it is $0.50$ and $0.52$.
\end{remark}

\begin{remark}[Questions]\label{rem:question}
(a) Is $\sigma_n\sim n/2$ almost surely in the setting of Theorem~\ref{thm:granville}? Is the proportion
of odd entries of $\wn$ asymptotically $\frac12$?
(b) For the primes, statement (i) of Theorem~\ref{thm:complete} for every $n\ge1$ is a strengthening of
Gilbreath's conjecture, checked up to $10^9$ in Remark~\ref{rem:bc}(a). Theorem~\ref{thm:complete} is
its analogue in the model, where it holds from some random point on; in the samples of
Remark~\ref{rem:bc}(b) that point was at most $20$.
\end{remark}

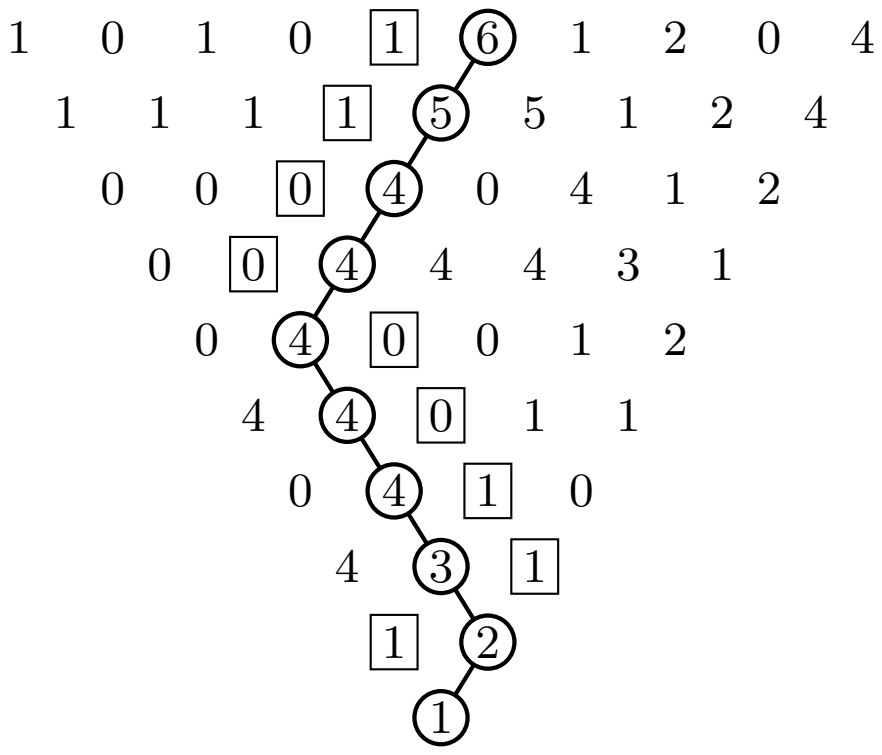
\begin{figure}[!b]
\centering
\begin{tikzpicture}[x=0.62cm,y=0.5cm,font=\footnotesize]
 \foreach \row [count=\r from 0] in {{1,0,1,0,1,6,1,2,0,4},{1,1,1,1,5,5,1,2,4},{0,0,0,4,0,4,1,2},
     {0,0,4,4,4,3,1},{0,4,0,0,1,2},{4,4,0,1,1},{0,4,1,0},{4,3,1},{1,2},{1}}{
   \foreach \v [count=\j from 0] in \row {\node[inner sep=0pt] at (\j+0.5*\r,-\r) {$\v$};}
 }
 \foreach \r/\j in {0/5,1/4,2/3,3/2,4/1,5/1,6/1,7/1,8/1,9/0}{\draw[thick] (\j+0.5*\r,-\r) circle (5pt);}
 \foreach \ra/\ja/\rb/\jb in {0/5/1/4,1/4/2/3,2/3/3/2,3/2/4/1,4/1/5/1,5/1/6/1,6/1/7/1,7/1/8/1,8/1/9/0}{
   \draw[thick,shorten <=5pt,shorten >=5pt] (\ja+0.5*\ra,-\ra) -- (\jb+0.5*\rb,-\rb);}
 \foreach \r/\j in {0/4,1/3,2/2,3/1,4/2,5/2,6/2,7/2,8/0}{
   \draw (\j+0.5*\r-0.25,-\r-0.36) rectangle (\j+0.5*\r+0.25,-\r+0.36);}
\end{tikzpicture}
\caption{The larger-parent path of Remark~\ref{rem:erosion}, in the triangle of the ten normalized gaps
between the consecutive primes $97,101,\dots,149$. Circles: the path from the bottom vertex up to the top
row; it ends at the gap between $113$ and $127$, whose normalized value is $6$. Boxes: the smaller
parents met on the way. The bottom entry is $6-(1+1+0+0+0+0+1+1+1)=1$.}\label{fig:erosion}
\end{figure}

\begin{remark}[Erosion]\label{rem:erosion}
Starting from an entry of the array, move up to the larger of its two parents until the top row is
reached, at $a_m$ say. Since $|x-y|=\max(x,y)-\min(x,y)$, the entry equals $a_m$ minus the sum of the
smaller parents met on the way (Figure~\ref{fig:erosion}). So an entry $\ge2$ deep in the array is a term of the top row that has
been eroded by the smaller parents along a path, and only non-zero ones erode it. For the primes the erosion rate is about $\frac12$ per row
once the scales are separated: among the entries at depths $40,50,60,\dots$ of the array of the odd
primes up to $10^9$ whose larger parent is at least $6$ and whose smaller parent is $0$ or $1$, the
smaller parent is $1$ in $52.6\%$ of $1{,}177{,}507$ cases. This agrees with
$\sigma_n\approx n/2$, and it fits the measurements of Plouffe \cite{Pl} (the number of rows needed
before only $0$ and $2$ remain is about $0.83$ times the largest gap, on average over blocks of primes
up to $10^{14}$) and of Ross \cite{Ro} (a spike of height $G$ in a background of small gaps is felt at
the left edge up to distance about $G$). The right antidiagonal issued from $a_m$ reaches the left edge
after $m$ rows, so a gap endangers the left diagonal only if it is of the order of its own index;
gaps of size $\sqrt n$, as in Theorem~\ref{thm:granville}, are far from that. None of this is proved.
\end{remark}

\section{Remarks}

\begin{remark}[What is not proved]
(a) The literal model of \cite{Ba}, starting at $n\ge3$; see Remark~\ref{rem:scope}(a).
(b) Sieve levels with $q\log z$ not small; see Remark~\ref{rem:scope}(c). A positive density of good
indices is far more than Lemma~\ref{lem:weighted} needs (any $|\cJ_n|\ge n^{1/2+\delta}$ would do), so a
count with windows of bounded length and density $\Pi^{O(1)}$ should cover this range.
(c) Nothing here bears on the primes themselves. The deterministic criterion
\cite[Theorem~1.6]{CHT} is a sufficient condition: no large initial values, no long block of zeros and no
long shallow $\{0,d\}$-valued block in the array. For the prime gaps the first follows from Cram\'er's
conjecture, and the other two remain open.
(d) The true size of $\sigma_n$; see Remark~\ref{rem:question}.
\end{remark}

\begin{remark}[Constants]
The theorems are qualitative. The constant $B'$ in Section~\ref{sec:twin} is enormous, so $\kappa_1$ is
minute, and $\kappa$, $c_0$ and the threshold for ``large $n$'' inherit this. No attempt was made to
optimize: H\"older's inequality with a smaller exponent, or an asymptotic evaluation of $M_1$ and $M_2$,
would give reasonable values. Numerically, for $z=7,11,13,17,19,23$ the proportion of units with
$Y(s)>0$ (twin pairs at shifts in $30\Z$ on both sides) is between $0.17$ and $0.25$, the proportion with
properties (i) and (ii) of Proposition~\ref{prop:twin} is at least $0.98$, and $M_2/(Q\varpi\Pi^9L^4)$ is
between $0.77$ and $1.22$, against the bound $144\,C_{B'}$.
\end{remark}

\begin{remark}[Numerical checks]\label{rem:checks}
The following were verified by computation (the programs are included as ancillary files with the arXiv
version of this paper): the
backward law of Lemma~\ref{lem:backward} by exact rational enumeration on small models (no discrepancy in
$21{,}063$ cases, including models with some $q_l=1$); the expectation bound in the proof of
Lemma~\ref{lem:weighted} on small models; Lemmas~\ref{lem:pb} and~\ref{lem:ratio} on random instances with up to $2600$ variables
(no violation in $1.2\cdot10^5$ tests); the identity between $M_1,M_2$ computed by brute force over a full period and by \eqref{eq:crt}, and the
bound $N(\fh)\le Q\varpi\Pi^kF(\fh)$ for every tuple, for $z\le23$; Proposition~\ref{prop:towers} by
enumeration of all towers for $14$ pairs $(n,D)$ with $n\le7$, $D\le5$; and, in the terminology of Section~1.2, the fraction of
indices of the wheel modulo $\prod_{p\le z}p$ that are $10$-good ($0.986$, $0.938$, $0.917$ for
$z=13,19,23$), against a least $W$ for which every index is $W$-good of $13$, $25$, $32$.
Added with Sections~\ref{sec:folding} and~\ref{sec:window}: Lemmas~\ref{lem:corner}
and~\ref{lem:fold}, Proposition~\ref{prop:complete} with its explicit hole, and the identity of
Remark~\ref{rem:erosion}, on all sequences of length at most $6$
with entries at most $4$, of length $7$ with entries at most $3$, and on random longer ones. The
programs behind Remarks~\ref{rem:growth}--\ref{rem:erosion} are among the ancillary files as well;
their output is not used in any proof. Figures~\ref{fig:rays}, \ref{fig:escape} and~\ref{fig:halves}
are schematic; the data of Figure~\ref{fig:window} and the entries of Figure~\ref{fig:erosion} are
computed by one of these programs. The proofs in Sections~\ref{sec:folding} and~\ref{sec:window},
including those of Lemmas~\ref{lem:odd} and~\ref{lem:deep} and of Theorem~\ref{thm:complete}, were read
by one independent AI-assisted pass, which was asked to find errors: it re-derived the index ranges, the
measurability claims, the supermartingale step, the application of Lemma~\ref{lem:weighted} to shifted
sequences and the comparison of the scales $n$ and $\lfloor n/2\rfloor$, reported no error and no gap,
and made nine remarks on wording, which are incorporated. This is one automated reading, not a
refereeing by a mathematician.
\end{remark}

\section*{Acknowledgements}
The authors used Claude (Anthropic), an AI assistant, in drafting the text, in the checking passes
described in Section~\ref{sec:status}, and in writing and running the computations of
Remark~\ref{rem:checks}. The authors are responsible for the content of the paper.

\end{document}